\documentclass[11pt,letterpaper]{article}
\usepackage[margin=1in]{geometry}
\usepackage[T1]{fontenc}
\usepackage{mathptmx}
\usepackage{amsmath,amssymb,amsthm}
\usepackage{microtype}
\usepackage{graphicx,tikz}
\usepackage{placeins}
\usetikzlibrary{arrows.meta,calc,patterns}
\usepackage{xcolor}
\usepackage{enumerate}
\usepackage[colorlinks=true,linkcolor=blue!45!black,citecolor=blue!45!black,urlcolor=blue!45!black]{hyperref}
\usepackage[nameinlink,noabbrev]{cleveref}
\hypersetup{pdftitle={Tilings of rectangles and p-harmonic functions on planar graphs},pdfauthor={David Pechersky}}
\newtheorem{theorem}{Theorem}[section]

\theoremstyle{definition}
\newtheorem{definition}[theorem]{Definition}

\theoremstyle{remark}
\newtheorem{remark}[theorem]{Remark}
\numberwithin{equation}{section}
\newcommand{\Ep}{\mathcal E_p}

\newcommand{\Dzero}{D_{p,0}}

\DeclareMathOperator{\capop}{Cap}
\DeclareMathOperator{\osc}{osc}

\DeclareMathOperator{\Lip}{Lip}
\newcommand{\R}{\mathbb R}

\usepackage{xfrac} 
\usepackage[dvipsnames]{xcolor}
\graphicspath{ {./images/} }
\usepackage{enumitem}
\usetikzlibrary{decorations.markings,decorations.pathreplacing,shapes.geometric}
\colorlet{figA}{blue!70!black}
\colorlet{figB}{orange!85!black}
\colorlet{figE}{orange!90!black}
\colorlet{figEfill}{orange!30}
\colorlet{figPath}{blue!75!black}
\colorlet{figLevel}{red!75!black}
\colorlet{figFace}{red!70!black}
\colorlet{figTile}{black!4}
\tikzset{
  pprimal/.style={line width=0.6pt, black},
  pvtx/.style={black},
  pzcirc/.style={line width=0.9pt, black!75},
  pdual/.style={line width=0.45pt, densely dashed, black!40},
  pdvtx/.style={draw=black!50, fill=white, rectangle, inner sep=1.2pt, line width=0.45pt},
  ptile/.style={fill=figTile, draw=black!60, line width=0.3pt},
  pframe/.style={line width=0.7pt, black},
  cylside/.style={line width=0.45pt, densely dashed, black!60},
  pvseg/.style={line width=2.2pt},
  pfseg/.style={line width=2.2pt},
  midarrow/.style={postaction={decorate},
     decoration={markings, mark=at position #1 with {\arrow{Stealth[length=6pt,width=5pt]}}}},
  midarrow/.default=0.55,
}

\theoremstyle{plain}
\newtheorem{thm}{Theorem}[section]
\newtheorem{lem}[thm]{Lemma}

\newtheorem{cor}[thm]{Corollary}

\theoremstyle{definition}

\numberwithin{equation}{section}
\numberwithin{thm}{section}
\numberwithin{defn}{section}

\title{Rectangle tilings and $p$-harmonic functions on planar graphs}
\author{David Pechersky}
\date{March 2026}

\begin{document}

\maketitle

\begin{abstract}

A classic result of Benjamini and Schramm says that a planar graph with uniformly bounded degrees admits nonconstant bounded harmonic functions if and only if a simple random walk on this graph is transient. Benjamini and Schramm give two proofs of this result: one using circle packings and one using square tilings. Both circle packings and square tilings can be thought of as discrete conformal maps. In both cases, uniformizing our graph in this way endows the graph with a geometry that is better than the usual graph metric for the analysis of harmonic functions.

In this work, we introduce a tiling of a cylinder by rectangles, coming from a $p$-harmonic potential on a planar graph and its $q$-harmonic conjugate. This generalizes the square tiling construction of Benjamini and Schramm and provides a favorable geometry for the analysis of $p$-harmonic functions. This allows us to prove that, if $p\geq{2}$, a planar graph with uniformly bounded degrees admits nonconstant $p$-harmonic functions with finite $p$-energy if and only if the graph is $p$-nonparabolic. Furthermore, when the graph $G$ has a unique $p$-nonparabolic end, we show that any continuous function on the boundary of our tiling extends uniquely to a $p$-harmonic function on the graph. This is similar in spirit to prior work of Georgakopoulos, which identified the Poisson boundary of a planar graph with the square tiling boundary, as well as previous work of Hutchcroft which showed that harmonic functions of finite Dirichlet energy on a graph are uniquely characterized by their boundary behavior in the circle-packing embedding.    
\end{abstract}

\section{Introduction}

In \cite{BS-circle}, Benjamini and Schramm prove that every transient planar graph of bounded degree admits nonconstant bounded harmonic functions with finite Dirichlet energy. In the proof, circle packings are used to endow the graph with a geometry that is better than the usual graph metric for the study of harmonic functions. A circle packing is a collection of disks, $P=(D_{x})_{x\in{X}}$ with disjoint interiors, in the plane, the Riemann sphere, or more generally, on a genus-$g$ surface endowed with the hyperbolic metric. The (finite) Circle Packing Theorem says that any finite planar graph can be realized as the tangency graph of a disk packing in the Riemann sphere. That is, if we have a planar graph $G=(V,E)$, there is a disk packing $P=(D_{v})_{v\in{V}}$ in the Riemann sphere so that the disks $D_{v}$ and $D_{w}$ are tangent iff $\{v,w\}\in{E}$. Furthermore, if our graph is a triangulation, the corresponding disk packing is unique up to M\"obius transformations and reflections. This was extended to infinite planar graphs in work of He and Schramm. Given a disk packing $P=(D_{x})_{x\in{X}}$, the \emph{carrier} of this disk packing, denoted $\text{carrier}(P)$, is the union of all of the disks in the packing along with the interstices formed by any triplet of mutually tangent disks. An infinite triangulation is \emph{$CP$-parabolic}, if it can be realized as the tangency graph of a disk packing $P$ with $\text{carrier}(P)=\mathbb{\mathbb{R}}^{2}$. Similarly, an infinite triangulation is \emph{$CP$-hyperbolic} if it can be realized as the tangency graph of a disk packing $P$ with $\text{carrier}(P)=\mathbb{D}$. In \cite{HS95}, He and Schramm show that a one-ended, bounded-degree infinite triangulation is $CP$-parabolic if and only if it is recurrent. Otherwise, it is $CP$-hyperbolic (see Theorem 1.1 of \cite{HS95}). Furthermore, by Theorem 0.3 of \cite{HS93}, the corresponding disk packings in the plane or the unit disk are unique up to Mobius transformations and reflections. A nice exposition of this result can be found in Chapter 4 of \cite{pmrwcp}. More generally, in \cite{GNS17}, Gurel-Gurevich, Nachmias, and Souto show that an infinite triangulation (not necessarily one-ended) is recurrent if and only if it can be realized as the tangency graph of a disk packing in the Riemann sphere with $\text{carrier}(P)=\widehat{\mathbb{C}}\setminus{K}$ for some polar set $K$. Note that if $K$ has uncountably many connected components, Theorem 0.3 of \cite{HS93} does not apply and so it is not clear whether we have uniqueness up to M\"obius transformations and reflections for the corresponding disk packing.

\begin{figure}[htbp]
\centering
\input{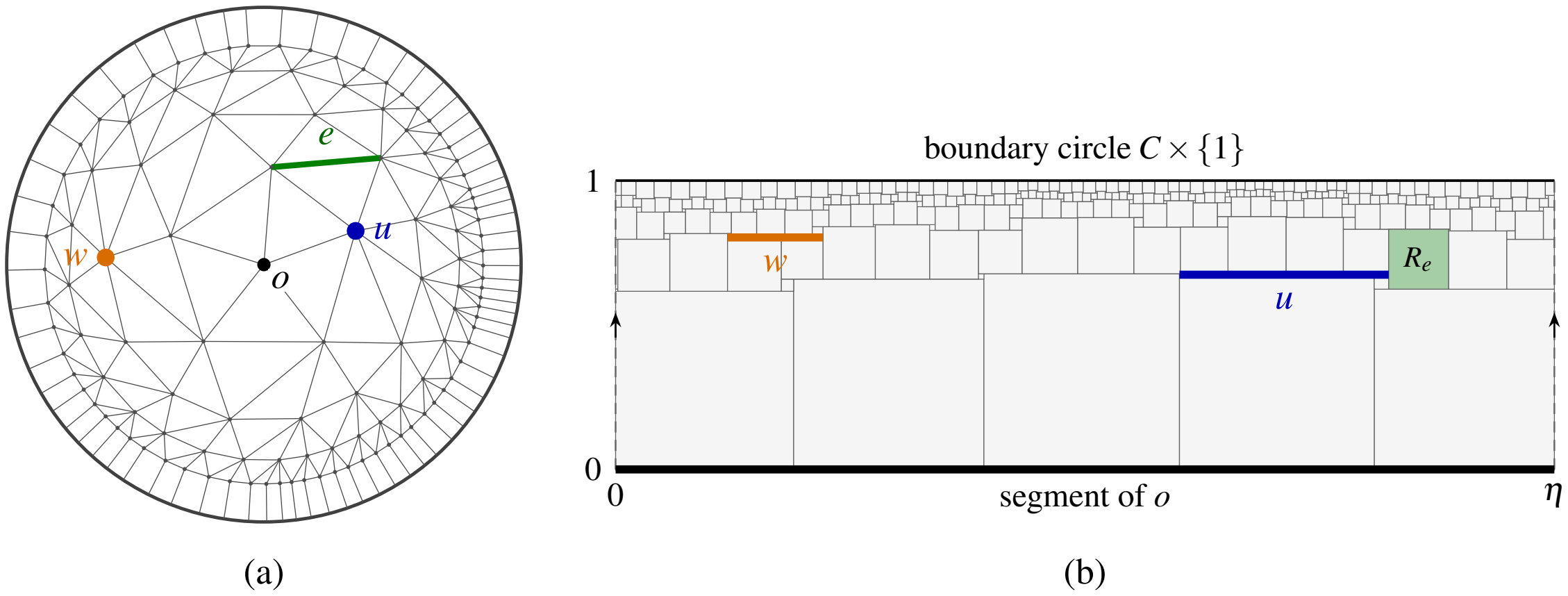}
\caption{The square tiling of Benjamini and Schramm, i.e.\ the case $p=2$ of the construction in Section~\ref{sec: p-harmonic tilings for finite graphs}, computed exactly for a finite portion of a transient planar triangulation of bounded degree. (a)~The graph, drawn in a disk with the root $o$ at the center; its outer boundary is wired to a single sink, drawn as the outer circle. (b)~The tiling of the cylinder $(\mathbb{R}/\eta\mathbb{Z})\times[0,1]$, cut open along a vertical line (the two dashed sides are identified). Each edge gives a square, such as the square $R_e$ of the edge $e$. Each vertex gives a horizontal segment, such as those of $u$ and $w$, which carries the squares of the incident edges directly above and below it; the bottom circle is the segment of $o$. Moving counterclockwise around $o$ in (a) corresponds to moving to the right in (b). As the graph is exhausted, the squares accumulate at the top circle $C\times\{1\}$, which serves as a boundary.}
\label{fig:square-tiling}
\end{figure}

In the companion paper \cite{BS-square}, Benjamini and Schramm showed how square tilings, first introduced by Brooks, Smith, Stone, and Tutte \cite{BSST}, provide yet another geometry in which to study harmonic functions, giving another proof of the same result. The squares in the tiling are indexed by edges of the graph and tile a cylinder. They arise from a harmonic potential on the graph and its harmonic conjugate. Vertices of the graph correspond to connected components of horizontal line segments in the tiling, and the top circle of the cylinder serves as a boundary. See Figure~\ref{fig:square-tiling}.

In addition to showing that the recurrence or transience of a planar graph of uniformly bounded degree tells us whether this graph admits nonconstant, bounded harmonic functions, Benjamini and Schramm also prove a variety of results connecting the Poisson boundary of a uniquely absorbing, transient planar graph of bounded degree, to the Euclidean boundary of the corresponding square tiling. In particular, they show that given a continuous function, defined on the boundary of the corresponding square tiling, there is a bounded harmonic function on the graph which can be viewed as its harmonic extension. Furthermore, if our boundary data is not just continuous but Lipschitz, this harmonic extension has finite Dirichlet energy (see Theorem 5.1 of \cite{BS96 - square tilings}). These results were refined by Georgakopoulos, who showed that the Poisson boundary of a uniquely absorbing, transient planar graph with bounded degree coincides with the boundary of the corresponding square tiling \cite{G16}. The corresponding result for circle packings is due to Angel, Barlow, Gurel-Gurevich, and Nachmias \cite{ABGN16}. A unified treatment of these two results, due to Hutchcroft and Peres, can be found in \cite{HP17}. Finally, in \cite{H19}, Hutchcroft gives an explicit linear isomorphism between the space of functions of finite energy on a transient, simple plane triangulation with uniformly bounded degrees is isomorphic to the space of functions of finite Dirichlet energy on the unit disk, using circle packings.


In this work, we introduce a nonlinear version of this tiling construction, coming from a $p$-harmonic potential and its $q$-harmonic conjugate. Throughout this work, $q=\frac{p}{p-1}$. This gives a tiling of a cylinder by rectangles which we call a \emph{$p$-harmonic tiling}. When $p=2$, the
rectangles are squares and we recover the construction from \cite{BS-square}.

Throughout this paper, all graphs are connected and locally finite, and multiple edges are allowed. Loops may be discarded. The degree counts edges with their multiplicities. All neighbor sums are over incident edges, so a neighbor joined by several edges appears once for each such edge. A
function $f:V\to\R$ is \emph{$p$-harmonic} at $v\in{V}$ if
\[
 \Delta_p f(v)=\sum_{w:w\sim v}|f(w)-f(v)|^{p-2}(f(w)-f(v))=0
.
\]
Its $p$-energy is $\Ep(f)=\sum_{\{u,v\}\in E}|f(v)-f(u)|^p$, with every
unoriented edge counted once. An infinite graph is \emph{$p$-nonparabolic}
if
\[
 \capop_p(o):=\inf\{\Ep(f): f:V\rightarrow{\mathbb{R}}\text{ has finite support and }f(o)=1\}>0.
\]
Otherwise it is \emph{$p$-parabolic}. Whether a graph is $p$-parabolic or $p$-nonparabolic is independent of the choice of vertex $o\in{V}$. Using $p$-harmonic tilings, we show that: 

\begin{theorem}\label{thm:existence}
Let $2\leq p<\infty$, and let $G$ be an infinite planar graph with uniformly bounded
degrees. Then $G$ admits a nonconstant, bounded $p$-harmonic function with finite
$p$-energy if and only if $G$ is $p$-nonparabolic.
\end{theorem}

This theorem also follows from existing nonlinear
potential theory. Theorem~4 of Benjamini and Schramm
\cite{BS-nonlinear}, says that if $G=(V,E)$ is infinite, connected, $p$-nonparabolic, and $p$-resolvable, then there are nonconstant, bounded $p$-harmonic functions of finite $p$-energy on $G$. Theorem~4.1 of \cite{BS-circle} says that any planar graph with uniformly bounded degrees is $2$-resolvable. Since $\ell^{2}(E)\subseteq{\ell^{p}(E)}$ for any $p\geq{2}$, $2$-resolvability implies $p$-resolvability. Hence, any $p$-nonparabolic planar graph with uniformly bounded degrees admits bounded, nonconstant, $p$-harmonic functions with finite $p$-energy. The fact that there are no bounded $p$-harmonic functions or $p$-harmonic functions of finite $p$-energy on a $p$-parabolic graph is classical. Hence, Theorem \ref{thm:existence} follows. 

The advantage of our $p$-tiling proof is twofold. Firstly, it gives a more explicit construction of bounded, nontrivial, $p$-harmonic functions of finite $p$-energy on a $p$-nonparabolic graph. Secondly, the $p$-harmonic tiling is an embedding of our graph into the cylinder $\mathcal{C}=C\times{[0,1)}$, where
\begin{align*}
    C=\mathbb{R}/\eta\mathbb{Z}, && \eta=\capop_{p}(o).
\end{align*}
Under this embedding, the boundary of the tiling, $\partial{\mathcal{C}}=C\times\{1\}$, gives us a natural notion of boundary for our graph. We will show that for continuous boundary data $f:\partial{\mathcal{C}}\rightarrow{\mathbb{R}}$, we can always solve the Dirichlet problem for the $p$-Laplacian on $G$ with this boundary data:  

\begin{theorem}\label{thm:boundary-intro}
(Informal statement) Let $2\leq p<\infty$, and let $G$ be a uniquely $p$-absorbing, planar graph of maximum degree $\Delta$. Given a vertex $v\in{V}$, let $(x,t)=(x_{v},t_{v})\in{\mathcal{C}}$ be its embedding in $\mathcal{C}$ under the $p$-harmonic tiling. Then for every Lipschitz function $\varphi:C\to\R$ there is a bounded, $p$-harmonic function $f:V\rightarrow{\mathbb{R}}$ with finite $p$-energy such that:
\begin{equation}\label{eq:intro-rate}
 |f(v)-\varphi(x_{v})|
 \leq C_{p,\Delta}\bigl(\osc_C\varphi+
             \sqrt\eta\,\|\varphi\|_{\Lip(C)}\bigr)
             (1-t_{v})^\frac{p-1}{3p-1},
 \qquad \text{ for all }v\in V,
\end{equation}
where $\|\varphi\|_{\Lip(C)}$ is the Lipschitz seminorm of $\phi$ on $C$ with respect to arclength, and $\osc_C\varphi$ is the oscillation of $\varphi$ on $C$ with respect to arclength. More generally, every continuous $\varphi:C\to\R$ has a bounded,
$p$-harmonic extension $f:V\rightarrow{\mathbb{R}}$, satisfying:
\begin{equation}\label{eq:intro-continuous}
 |f(v)-\varphi(x_{v})|
 \leq C_{p,\Delta,\eta}\,\omega_\varphi\bigl((1-t_{v})^\beta\bigr),
 \qquad\text{ for all } v\in V,
\end{equation}
where
$\omega_\varphi(r)=\sup\{|\varphi(x)-\varphi(y)|:d_C(x,y)\leq r\}$ is the modulus of continuity of $\varphi$ on $C$ with respect to arclength.
\end{theorem}
Roughly speaking, a graph is uniquely $p$-absorbing if it has a unique $p$-nonparabolic end. Uniquely $p$-absorbing planar graphs are the largest class of graphs for which the $p$-harmonic tiling is well-defined. For precise definitions and constructions, see Sections \ref{sec: p-harmonic tilings for finite graphs} and \ref{sec: p-harmonic tilings for infinite graphs}. To our knowledge, the estimates in Theorem \ref{thm:boundary-intro} are new, even for harmonic functions on square tilings.

The rest of this paper is organized as follows. In Section \ref{sec: p-harmonic tilings for finite graphs} we define $p$-harmonic tilings in the case of finite planar graphs with a distinguished source and sink. In Section \ref{sec: p-harmonic tilings for infinite graphs} we extend this definition to the case of infinite, $p$-nonparabolic graphs that are uniquely $p$-absorbing. In Section \ref{sec: boundary traces and finite energy extensions} we first reduce the proof of Theorem \ref{thm:existence} to the uniquely $p$-absorbing case. From there, we show how for a uniquely $p$-absorbing planar graph with uniformly bounded degrees, Lipschitz functions on the boundary of the corresponding $p$-harmonic tiling can be extended to nonconstant $p$-harmonic functions on the graph with finite $p$-energy. Finally, in Section \ref{sec: uniform convergence for continuous boundary data} we show that any continuous function on the boundary of a $p$-harmonic tiling can be extended to a $p$-harmonic function on the graph. Furthermore, we prove explicit quantitative estimates for the regularity of this extension near the boundary of the tiling in terms of the modulus of continuity of the boundary data.  

\section*{Statement on the use of generative AI}

The bulk of this work was finished in November 2025, prior to the advent of the kinds of powerful large language models that are available today. Generative AI was used only for producing figures and to streamline several of the proofs in Sections 3 and 4.   

\section{$p$-Harmonic tilings for finite graphs}
\label{sec: p-harmonic tilings for finite graphs}
Given a graph $G=(V,E)$, for any vertex $v\in{V}$, let $E(v)$ be the set of edges one of whose endpoints is $v$. Given a function $f:V\rightarrow{\mathbb{R}}$ and an oriented edge $e=(x,y)$, $df(e)=f(y)-f(x)$ is the gradient of $f$ across $e$. 

A \emph{planar map} is a planar graph $G=(V,E)$ along with a proper embedding of this graph into the Riemann sphere, viewed up to orientation-preserving homeomorphism of the Riemann sphere. Equivalently, we can think of finite planar maps as gluings of polygons along edges so that the resulting topological manifold is a sphere. Let $G=(V, E)$ be a finite, connected, planar map with distinguished source and sink vertices $a, z\in{V}$. Given $1<p<\infty$, let $h:V\rightarrow{\mathbb{R}}$ be the unique $p$-harmonic function on $V\setminus{\{a,z\}}$ so that $h(a)=0$, $h(z)=1$.

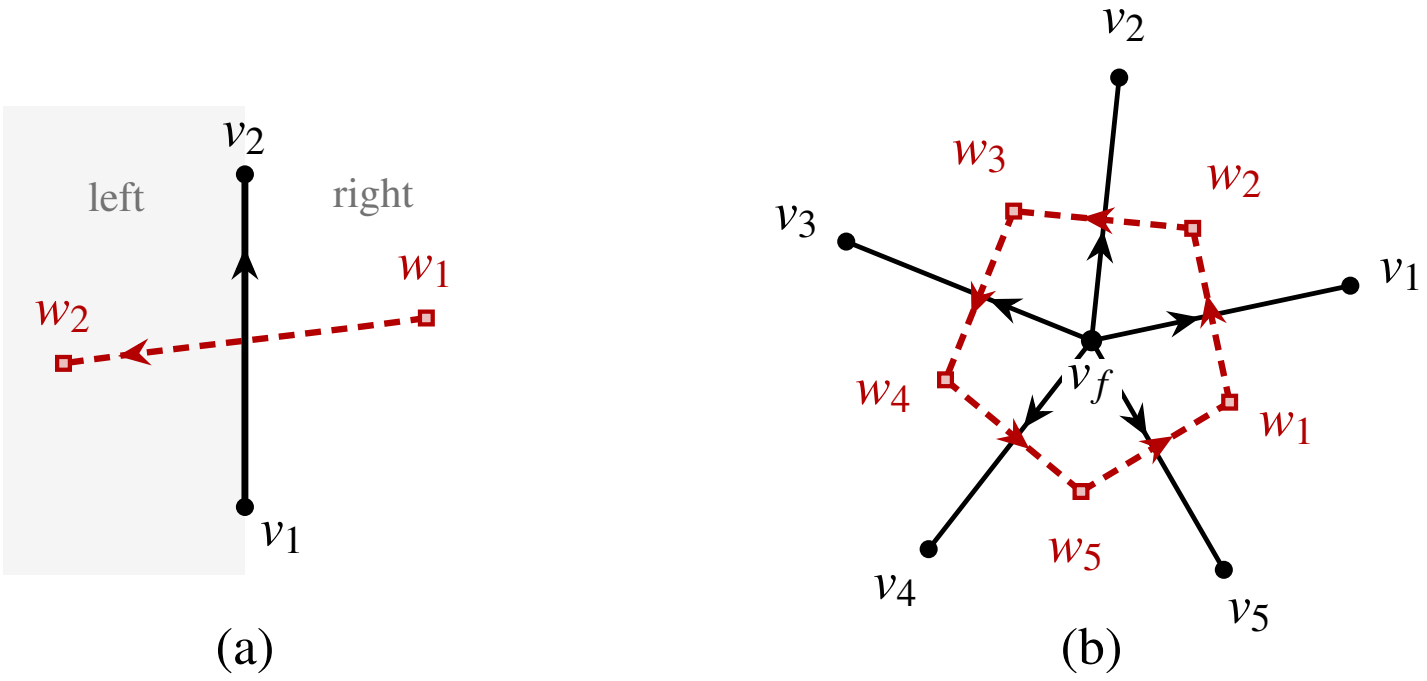
\begin{figure}[htbp]
\centering
\begin{tikzpicture}[>={Stealth[length=6pt,width=5pt]}]
\begin{scope}
  \fill[black!4] (-1.6,-1.55) rectangle (0,1.55);
  \node[font=\scriptsize, black!55] at (-0.85,0.95) {left};
  \node[font=\scriptsize, black!55] at (0.85,0.95) {right};
  \draw[pprimal, line width=1.3pt, midarrow=0.78] (0,-1.1) -- (0,1.1);
  \fill (0,-1.1) circle (1.7pt) node[below right=-1pt, font=\small] {$v_1$};
  \fill (0,1.1) circle (1.7pt) node[above, font=\small] {$v_2$};
  \draw[line width=1.2pt, figFace, densely dashed, midarrow=0.85] (1.2,0.15) .. controls (0.5,0.05) and (-0.5,-0.05) .. (-1.2,-0.15);
  \node[pdvtx, draw=figFace, fill=figFace!25, line width=0.8pt] at (1.2,0.15) {};
  \node[pdvtx, draw=figFace, fill=figFace!25, line width=0.8pt] at (-1.2,-0.15) {};
  \node[font=\small, figFace, above] at (1.2,0.22) {$w_1$};
  \node[font=\small, figFace, above] at (-1.2,-0.08) {$w_2$};
  \node[font=\small] at (0,-2.05) {(a)};
\end{scope}
\begin{scope}[shift={(5.6,0)}]
  \def\R{1.75}\def\r{1.0}
  \foreach \a/\i in {12/1, 84/2, 158/3, 232/4, 300/5}{
    \draw[pprimal, line width=0.9pt, midarrow=0.42] (0,0) -- (\a:\R);
    \fill (\a:\R) circle (1.7pt);
    \node[font=\small] at (\a:\R+0.35) {$v_{\i}$};
  }
  \foreach \a/\i in {336/1, 48/2, 121/3, 195/4, 266/5}{
    \coordinate (w\i) at (\a:\r);
  }
  \foreach \i/\j in {1/2, 2/3, 3/4, 4/5, 5/1}{
    \draw[line width=1.2pt, figFace, densely dashed, midarrow=0.62] (w\i) -- (w\j);
  }
  \foreach \a/\i in {336/1, 48/2, 121/3, 195/4, 266/5}{
    \node[pdvtx, draw=figFace, fill=figFace!25, line width=0.8pt] at (w\i) {};
    \node[font=\small, figFace] at (\a:\r+0.42) {$w_{\i}$};
  }
  \fill (0,0) circle (2pt);
  \node[font=\small, below=2pt, fill=white, inner sep=1pt] at (0,-0.05) {$v_f$};
  \node[font=\small] at (0,-2.05) {(b)};
\end{scope}
\end{tikzpicture}
\caption{(a)~The convention in \eqref{eqn: p-Cauchy-Riemann}: the dual edge $(w_1,w_2)$ crosses the primal edge $(v_1,v_2)$ from right to left, and then $\widetilde{h}(w_2)-\widetilde{h}(w_1)=|h(v_2)-h(v_1)|^{p-2}(h(v_2)-h(v_1))$. (b)~The face of $G^{\ast}$ corresponding to a vertex $v_f$ of $G$. Traversed counterclockwise, the boundary edge $(w_i,w_{i+1})$ of this face crosses the primal edge $(v_f,v_i)$ from right to left, so the increment of $\widetilde{h}$ along it is $|h(v_i)-h(v_f)|^{p-2}(h(v_i)-h(v_f))$. Summing around the face gives $\Delta_p h(v_f)$.}
\label{fig:face-sum}
\end{figure}

\begin{figure}[htbp]
\centering
\begin{tikzpicture}
\draw[pzcirc] (0.000,0.000) circle (2.565);
\draw[pdual] plot[smooth, tension=0.7] coordinates {(0.843,1.161) (-0.017,0.475) (-0.692,0.390)};
\draw[pdual] plot[smooth, tension=0.7] coordinates {(-0.692,0.390) (-0.423,-0.264) (-0.187,-0.776)};
\draw[pdual] plot[smooth, tension=0.7] coordinates {(-0.187,-0.776) (0.383,-0.239) (0.843,1.161)};
\draw[pdual] plot[smooth, tension=0.7] coordinates {(0.843,1.161) (0.017,1.448) (-0.848,1.678)};
\draw[pdual] plot[smooth, tension=0.7] coordinates {(-0.692,0.390) (-1.229,0.239) (-1.649,-0.570)};
\draw[pdual] plot[smooth, tension=0.7] coordinates {(-1.649,-0.570) (-0.756,-1.179) (-0.187,-0.776)};
\draw[pdual] plot[smooth, tension=0.7] coordinates {(-0.187,-0.776) (0.050,-1.154) (0.255,-1.806)};
\draw[pdual] plot[smooth, tension=0.7] coordinates {(0.255,-1.806) (0.858,-1.062) (1.709,-0.505)};
\draw[pdual] plot[smooth, tension=0.7] coordinates {(1.709,-0.505) (1.221,0.207) (0.843,1.161)};
\draw[pdual] plot[smooth, tension=0.7] coordinates {(1.709,-0.505) (1.971,1.048) (0.843,1.161)};
\draw[pdual] plot[smooth, tension=0.7] coordinates {(0.843,1.161) (0.079,2.255) (-0.848,1.678)};
\draw[pdual] plot[smooth, tension=0.7] coordinates {(-0.848,1.678) (-1.893,1.183) (-1.649,-0.570)};
\draw[pdual] plot[smooth, tension=0.7] coordinates {(-1.649,-0.570) (-0.772,-2.120) (0.255,-1.806)};
\draw[pdual] plot[smooth, tension=0.7] coordinates {(0.255,-1.806) (1.116,-1.933) (1.709,-0.505)};
\draw[pprimal] (0.000,0.000) -- (-0.033,0.949);
\draw[pprimal] (0.000,0.000) -- (-0.846,-0.529);
\draw[pprimal] (0.000,0.000) -- (0.765,-0.478);
\draw[pprimal] (-0.033,0.949) -- (0.068,1.946);
\draw[pprimal, line width=1.6pt, figE] (-0.033,0.949) -- (-1.611,1.007);
\draw[pprimal] (-0.846,-0.529) -- (-1.611,1.007);
\draw[pprimal] (-0.846,-0.529) -- (-0.666,-1.830);
\draw[pprimal] (0.765,-0.478) -- (-0.666,-1.830);
\draw[pprimal] (0.765,-0.478) -- (0.950,-1.645);
\draw[pprimal] (0.765,-0.478) -- (1.678,0.892);
\draw[pprimal] (1.678,0.892) -- (2.265,1.204);
\draw[pprimal] (0.068,1.946) -- (0.090,2.563);
\draw[pprimal] (-1.611,1.007) -- (-2.175,1.359);
\draw[pprimal] (-0.666,-1.830) -- (-0.877,-2.410);
\draw[pprimal] (0.950,-1.645) -- (1.283,-2.221);
\draw[line width=1.6pt, figE, midarrow=0.7] (-0.033,0.949) -- (-1.611,1.007);
\draw[line width=1.2pt, figFace, densely dashed, midarrow=0.8] plot[smooth, tension=0.7] coordinates {(-0.848,1.678) (-0.822,0.978) (-0.692,0.390)};
\node[pdvtx, draw=figFace, fill=figFace!25, line width=0.8pt] at (-0.692,0.390) {};
\node[pdvtx] at (0.843,1.161) {};
\node[pdvtx] at (-0.187,-0.776) {};
\node[pdvtx, draw=figFace, fill=figFace!25, line width=0.8pt] at (-0.848,1.678) {};
\node[pdvtx] at (-1.649,-0.570) {};
\node[pdvtx] at (0.255,-1.806) {};
\node[pdvtx] at (1.709,-0.505) {};
\fill[pvtx] (0.000,0.000) circle (1.5pt);
\fill[figA] (-0.033,0.949) circle (1.5pt);
\fill[pvtx] (-0.846,-0.529) circle (1.5pt);
\fill[pvtx] (0.765,-0.478) circle (1.5pt);
\fill[pvtx] (1.678,0.892) circle (1.5pt);
\fill[pvtx] (0.068,1.946) circle (1.5pt);
\fill[figA] (-1.611,1.007) circle (1.5pt);
\fill[pvtx] (-0.666,-1.830) circle (1.5pt);
\fill[pvtx] (0.950,-1.645) circle (1.5pt);
\node[font=\small, above right=-1pt] at (0.000,0.000) {$a$};
\node[font=\small] at (1.345,2.530) {$z$};
\node[font=\small, figA, right=1pt] at (-0.033,0.949) {$x$};
\node[font=\small, figA, above left=-1pt] at (-1.611,1.007) {$y$};
\node[font=\small, figFace, above right=-1pt] at (-0.848,1.678) {$v$};
\node[font=\small, figFace, below left=-1pt] at (-0.692,0.390) {$w$};
\node[font=\small] at (0,-3.05) {(a)};
\filldraw[ptile] (4.100,-2.600) rectangle (5.963,-0.561);
\filldraw[ptile] (5.963,-2.600) rectangle (7.703,-0.628);
\filldraw[ptile] (7.703,-2.600) rectangle (10.100,-0.287);
\filldraw[ptile] (4.100,-0.561) rectangle (5.218,1.020);
\filldraw[ptile, fill=figEfill] (5.218,-0.561) rectangle (5.963,0.728);
\filldraw[ptile] (5.963,-0.628) rectangle (6.787,0.728);
\filldraw[ptile] (6.787,-0.628) rectangle (7.703,0.802);
\filldraw[ptile] (7.703,-0.287) rectangle (8.234,0.802);
\filldraw[ptile] (8.234,-0.287) rectangle (9.167,1.157);
\filldraw[ptile] (9.167,-0.287) rectangle (10.100,1.157);
\filldraw[ptile] (9.167,1.157) rectangle (10.100,2.600);
\filldraw[ptile] (4.100,1.020) rectangle (5.218,2.600);
\filldraw[ptile] (5.218,0.728) rectangle (6.787,2.600);
\filldraw[ptile] (6.787,0.802) rectangle (8.234,2.600);
\filldraw[ptile] (8.234,1.157) rectangle (9.167,2.600);
\draw[pframe] (4.100,-2.600) -- (10.100,-2.600);
\draw[pframe] (4.100,2.600) -- (10.100,2.600);
\draw[cylside] (4.100,-2.600) -- (4.100,2.600);
\draw[cylside] (10.100,-2.600) -- (10.100,2.600);
\node[left, font=\footnotesize] at (4.100,-2.600) {$h(a)=0$};
\node[left, font=\footnotesize] at (4.100,2.600) {$h(z)=1$};
\node[below, font=\footnotesize] at (4.100,-2.600) {$0$};
\node[below, font=\footnotesize] at (10.100,-2.600) {$\eta$};
\draw[-{Stealth[length=4pt]}, line width=0.5pt] (4.100,-0.120) -- (4.100,0.120);
\draw[-{Stealth[length=4pt]}, line width=0.5pt] (10.100,-0.120) -- (10.100,0.120);
\draw[pvseg, figA] (4.100,-0.561) -- (5.963,-0.561);
\draw[pvseg, figA] (5.218,0.728) -- (6.787,0.728);
\draw[pfseg, figFace] (5.218,-0.561) -- (5.218,2.600);
\draw[pfseg, figFace] (5.963,-2.600) -- (5.963,0.728);
\node[font=\small] at (5.590,0.084) {$R_e$};
\node[font=\small, figA, below] at (4.350,-0.561) {$x$};
\node[font=\small, figA, above] at (6.587,0.728) {$y$};
\node[font=\small, figFace, left] at (5.218,1.872) {$v$};
\node[font=\small, figFace, right] at (5.963,-1.664) {$w$};
\draw[densely dotted, black!70] (5.218,-0.561) -- (5.218,-2.950) (5.963,-0.561) -- (5.963,-2.950);
\draw[decorate, decoration={brace, mirror, amplitude=4pt}, line width=0.6pt] (5.218,-3.050) -- (5.963,-3.050) node[midway, below=4pt, font=\footnotesize] {$I_e=[\widetilde h(v),\widetilde h(w)]$};
\draw[densely dotted, black!70] (5.963,-0.561) -- (10.350,-0.561) (5.963,0.728) -- (10.350,0.728);
\draw[decorate, decoration={brace, amplitude=4pt}, line width=0.6pt] (10.450,0.728) -- (10.450,-0.561) node[midway, right=5pt, font=\footnotesize, align=left] {$J_e=[h(x),h(y)]$};
\node[font=\small] at (7.100,-3.05) {(b)};
\end{tikzpicture}
\caption{The $p$-harmonic tiling of a small planar map, computed exactly for $p=3$, with source $a$ at the center and sink $z$ drawn as the outer circle. (a)~The map $G$ (solid) and its dual $G^{\ast}$ (dashed, with dual vertices drawn as squares). The highlighted edge $e=\{x,y\}$, with $h(x)\leq h(y)$, is crossed by its dual edge $e^{\ast}=\{v,w\}$, and the directed edge $(x,y)$ crosses $(v,w)$ from left to right. (b)~The tiling of $(\mathbb{R}/\eta\mathbb{Z})\times[0,1]$ (the dashed sides are identified, and the horizontal scale is enlarged). The tile $R_e=I_e\times J_e$ has width $|h(y)-h(x)|^{p-1}$ and height $|h(y)-h(x)|$. Its bottom and top sides lie on the horizontal segments of $x$ and $y$, and its left and right sides lie on the vertical segments of the faces $v$ and $w$; compare parts (3) and (4) of Theorem~\ref{thm: finite tiling theorem}. Since $\widetilde{h}$ increases counterclockwise around $a$, moving counterclockwise in (a) corresponds to moving to the right in (b).}
\label{fig:tile-definition}
\end{figure}
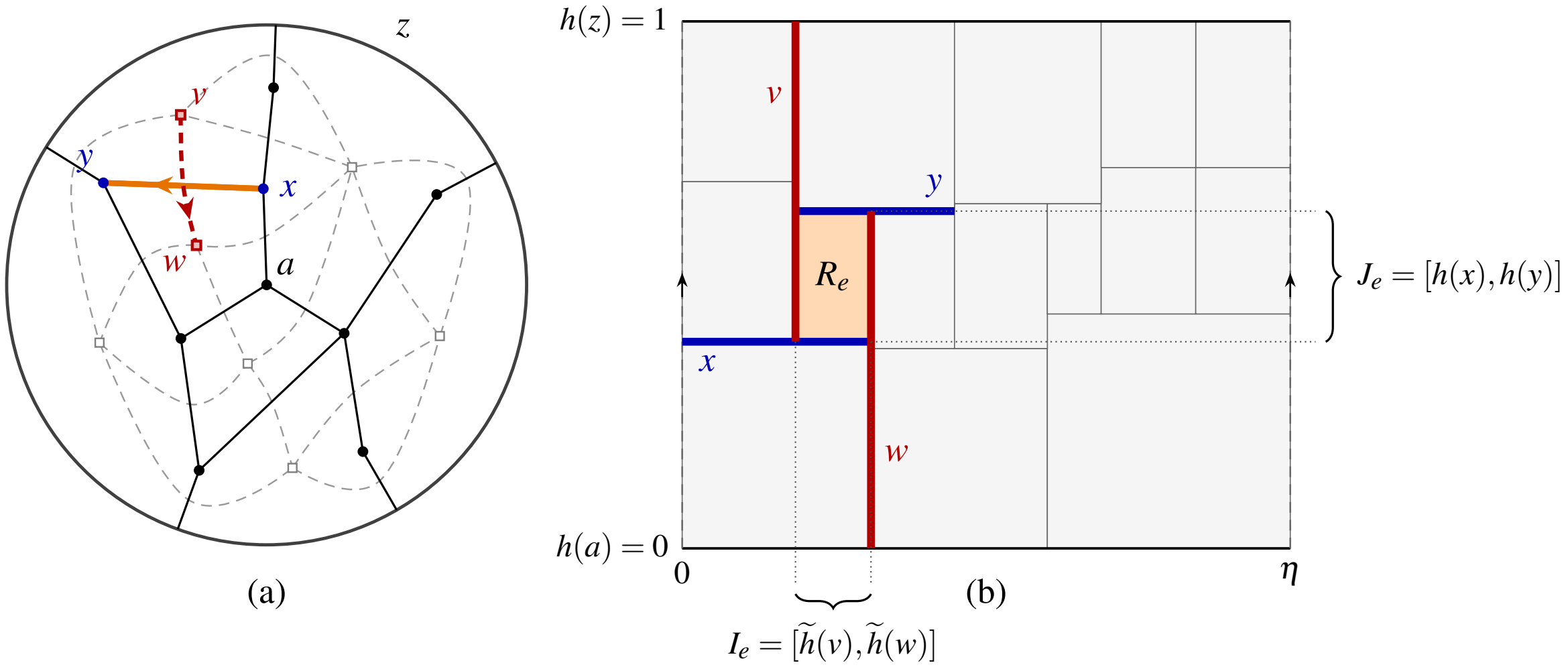

Let $G^{\ast}=(V^{\ast},E^{\ast})$ be the dual graph of $G$. Since $h$ is $p$-harmonic on $V\setminus{\{a,z\}}$, $h$ has a well-defined $q$-harmonic conjugate $\widetilde{h}:V^{\ast}\rightarrow{\mathbb{R}/\eta\mathbb{Z}}$, where $\eta=\mathcal{E}_{p}(h)$ and $q=\frac{p}{p-1}$ is the conjugate exponent of $p$. Up to an additive constant, $\widetilde{h}$ is the unique function satisfying: 
\begin{equation}
\label{eqn: p-Cauchy-Riemann}
    \widetilde{h}(w_{2})-\widetilde{h}(w_{1})=|h(v_{2})-h(v_{1})|^{p-2}(h(v_{2})-h(v_{1})),
\end{equation}
for any directed primal edge $(v_{1},v_{2})\in{\vec{E}}$ with corresponding dual directed edge $(w_{1},w_{2})\in{\vec{E^{\ast}}}$, oriented so that $(w_{1},w_{2})$ crosses $(v_{1},v_{2})$ from right to left. To see why Equation \ref{eqn: p-Cauchy-Riemann} uniquely specifies a $q$-harmonic function (up to additive constant), suppose $f$ is a face of $G^{\ast}$ with vertices $w_{1}, w_{2}, ..., w_{m}$, listed in counterclockwise order. Let $v_{f}$ be the vertex of $G$ corresponding to $f$ and let $v_{1}, v_{2}, ..., v_{m}$ be the neighbours of $v_{f}$ in $G$ so that $\{v_{f},v_{i}\}$ is the primal edge corresponding to the dual edge $\{w_{i},w_{i+1}\}$, where the index $i$ is viewed modulo $m$. Then:
\begin{align*}
    \sum_{i=1}^{m}(\widetilde{h}(w_{i+1})-h(w_{i}))=\sum_{i=1}^{m}|h(v_{i})-h(v_{f})|^{p-2}(h(v_{i})-h(v_{f}))=\Delta_{p}h(v_{f}).
\end{align*}
In other words, having defined the gradient of $\widetilde{h}$ as in Equation \ref{eqn: p-Cauchy-Riemann}, integrating this over the boundary of a face $f$ of $G^{\ast}$ gives us $\Delta_{p}h(v_{f})$, where $v_{f}$ is the vertex of $G$ corresponding to $f$. See Figure~\ref{fig:face-sum}.
By the definition of $h$, $\Delta_{p}h(v)=0$ for all $v\in{V\setminus{\{a,z\}}}$. To understand what happens at the faces of $G^{\ast}$ corresponding to $a$ and $z$, observe that:
\begin{align*}
    0&=\sum_{\vec{e}\in{\vec{E}}}|dh|^{p-2}dh(\vec{e})=\sum_{v\in{V}}\sum_{w:w\sim{v}}|h(w)-h(v)|^{p-2}(h(w)-h(v)) \\ &=\sum_{v\in{V}}\Delta_{p}h(v)=\Delta_{p}h(a)+\Delta_{p}h(z).
\end{align*}
Hence: 
\begin{equation*}
    \Delta_{p}h(z)=-\Delta_{p}h(a).
\end{equation*}
Similarly: 
\begin{align}
\label{eqn: eta is exactly the energy}
    \mathcal{E}_{p}(h)=\frac{1}{2}\sum_{v\in{V}}\sum_{w:w\sim{v}}(h(w)-h(v))\cdot{|dh|^{p-2}dh(v,w)}=-\sum_{v\in{V}}h(v)\Delta_{p}h(v)=-\Delta_{p}h(z).
\end{align}
In summa, we have that $\Delta_{p}h(a)=\mathcal{E}_{p}(h)=\eta$ and $\Delta_{p}h(z)=-\mathcal{E}_{p}(h)=-\eta$. Since the integral of $d\widetilde{h}$ over any closed curve in $G^{\ast}$ can be written as an integer linear combination of integrals of $d\widetilde{h}$ over boundaries of faces of $G^{\ast}$, we conclude that Equation \ref{eqn: p-Cauchy-Riemann} uniquely specifies $\widetilde{h}$ as a $(\mathbb{R}/\eta\mathbb{Z})$-valued function, up to an additive constant. To see that $\widetilde{h}$ is $q$-harmonic, suppose $w$ is a vertex of $G^{\ast}$ with neighbours $w_{1}, w_{2}, ..., w_{m}$ listed in counterclockwise order. Let $v_{1}, v_{2}, ..., v_{m}$ be the vertices of $G$ incident to the face of $G$ corresponding to $w$ so that viewing our indices modulo $m$, $\{w,w_{i}\}$ is the dual edge corresponding to the primal edge $\{v_{i},v_{i+1}\}$. By Equation \ref{eqn: p-Cauchy-Riemann}:
\begin{align*}
    \Delta_{q}\widetilde{h}(w)=\sum_{i=1}^{m}|\widetilde{h}(w_{i})-\widetilde{h}(w)|^{q-2}(\widetilde{h}(w_{i})-\widetilde{h}(w))=\sum_{i=1}^{m}(h(v_{i+1})-h(v_{i}))=0.
\end{align*}
\begin{definition}
    ($p$-harmonic tilings for finite graphs) Suppose $p>1$. Then the \emph{$p$-harmonic tiling} associated with a finite, connected planar map $G=(V,E)$ with distinguished source and sink vertices $a$ and $z$, is the collection of rectangles $\mathcal{R}=(R_{e})_{e\in{E}}$ indexed by edges of $G$, so that if $e=\{x,y\}$ is a primal edge with corresponding dual edge $e^{\ast}=\{v,w\}$, $h(x)\leq{h(y)}$, and the directed edge $(x,y)$ crosses $(v,w)$ from left to right, then: 
\begin{equation}
\label{eqn: p-harmonic tiling definition}
    R_{e}:=[\widetilde{h}(v),\widetilde{h}(w)]\times{[h(x),h(y)]}.
\end{equation}
\end{definition}
We frequently denote the interval $[\widetilde{h}(v),\widetilde{h}(w)]$ for a corresponding pair of primal and dual edges $\{x,y\}$ and $\{v,w\}$ as above by $I_{e}$ or $I_{e^{\ast}}$. Similarly, if we orient these edges, $I_{e}=I_{(x,y)}=I_{(y,x)}=I_{e^{\ast}}=I_{(v,w)}=I_{(w,v)}$. The interval $[h(x),h(y)]$ we will sometimes denote by $J_{e}$ or $J_{e^{\ast}}$. Similarly, if we orient these edges, $J_{e}=J_{(x,y)}=J_{(y,x)}=J_{e^{\ast}}=J_{(w,v)}=J_{(v,w)}$. See Figure~\ref{fig:tile-definition}.
As the name suggests, the collection of rectangles $\mathcal{R}=(R_{e})_{e\in{E}}$ tile the cylinder $(\mathbb{R}/\eta\mathbb{Z})\times{[0,1]}$:
\begin{thm}
\label{thm: finite tiling theorem}
    (Finite tiling theorem.) Suppose $\mathcal{R}=(R_{e})_{e\in{E}}$ is the $p$-harmonic tiling associated with the finite, connected planar map $G=(V,E)$, with distinguished source and sink vertices $a$ and $z$. Let $h:V\rightarrow{\mathbb{R}}$ be the unique function such that $h(a)=0$, $h(z)=1$, and $h$ is $p$-harmonic on $V\setminus{\{a,z\}}$. Then $\mathcal{R}$ is a tiling of the cylinder $(\mathbb{R}/\eta\mathbb{Z})\times{[0,1]}$, where $\eta=\mathcal{E}_{p}(h)=\Delta_{p}h(a)$. That is: 
    \begin{enumerate}
        \item For any distinct edges $e_{1}, e_{2}\in{E}$, $R_{e_{1}}$ and $R_{e_{2}}$ have disjoint interiors. 
        \item $\bigcup\limits_{e\in{E}}R_{e}=(\mathbb{R}/\eta{\mathbb{Z}})\times{[0,1]}$.
        \item For any vertex $v\in{V\setminus{\{a,z\}}}$, define: 
        \begin{align*}
            I_{v}:=\bigcup_{e\in{E(v)}}I_{e}, && \vec{E}_{+}(v):=\{(v,y)\in\vec{E}:h(y)\geq{h(v)}\}, && \vec{E}_{-}(v):=\{(v,y)\in{\vec{E}}:h(y)<h(v)\}.
        \end{align*}
        Then $I_{v}$ is connected and:
        \begin{equation*}
            I_{v}=\bigcup_{e\in{\vec{E}_{+}(v)}}I_{e}=\bigcup_{e\in{\vec{E}_{-}(v)}}I_{e}.
        \end{equation*}
        for all $v\in{V\setminus{\{a,z\}}}$.
        \item Similarly, for any vertex $w\in{V^{\ast}}$, define: 
        \begin{align*}
            J_{w}=\bigcup_{e\in{E^{\ast}(w)}}J_{e}, && \vec{E_{+}^{\ast}}:=\{(w,x):I_{(w,x)}=[\widetilde{h}(w),\widetilde{h}(x)]\}, && \vec{E_{-}^{\ast}}:=\{(w,x):I_{(w,x)}=[\widetilde{h}(x),\widetilde{h}(w)]\}.
        \end{align*}
        Then $J_{w}$ is connected and: 
        \begin{equation*}
            J_{w}=\bigcup_{e\in{\vec{E}_{+}^{\ast}(w)}}J_{e}=\bigcup_{e\in{\vec{E}^{\ast}_{-}(w)}}J_{e}.
        \end{equation*}
    \end{enumerate}
\end{thm}
The geometric meaning of condition (3) is that primal vertices $v\in{V}$ correspond to connected components of horizontal edges of rectangles in our embedding. Similarly, condition (4) says that faces of $G$ correspond to connected components of vertical edges of rectangles in our embedding. To prove Theorem \ref{thm: finite tiling theorem}, we first need to introduce some notation. For any $c\in{(0,1)}$ and any $r\in{(0,\eta)}$, define: 
\begin{align*}
    \mathcal{L}_{c}(h):=\{(x,y)\in{\vec{E}}: h(x)<c\leq{h(y)}\} , && \mathcal{L}^{\ast}_{r}(\widetilde{h}):=\{(u,v)\in{\vec{E}^{\ast}}:r\in{I_{(u,v)}}=[\widetilde{h}(u),\widetilde{h}(v)]\}.    
\end{align*}
Then the $c$-level-set of $h$, which we denote by $\mathcal{L}_{c}^{\ast}(h)$, is the set of edges of $E^{\ast}$ that are dual to edges of $\mathcal{L}_{c}(h)$, oriented so that if $(x,y)\in{\mathcal{L}_{c}(h)}$ and $(u,v)\in{\mathcal{L}_{c}^{\ast}(h)}$ is the corresponding dual directed edge, then $(u,v)$ crosses $(x,y)$ from left to right. Similarly, the $r$-level-set of $\widetilde{h}$, which we denote by $\mathcal{L}_{r}(\widetilde{h})$ is the set of primal edges that are dual to edges of $\mathcal{L}_{r}(\widetilde{h})$, oriented so that if $(u,v)\in{\mathcal{L}_{r}(\widetilde{h})}$ and $(x,y)\in{\mathcal{L}_{r}(\widetilde{h})}$ is the corresponding primal directed edge, then $(x,y)$ crosses $(u,v)$ from right to left. The reason why level sets of $h$ are collections of dual edges and level sets of $\widetilde{h}$ are collections of primal edges is made clear by the following lemma:   
\begin{lem}
\label{lemma: level set combinatorics}
    Suppose $G=(V,E)$ is a finite planar map, $a$ and $z$ are distinct vertices of $G$, and $h:V\rightarrow{\mathbb{R}}$ is the unique function on $G$ such that $h(a)=0$, $h(z)=1$, and $h$ is $p$-harmonic on $V\setminus{\{a,z\}}$. Let $\widetilde{h}:V^{\ast}\rightarrow{\mathbb{R}/\eta\mathbb{Z}}$ be a harmonic conjugate of $h$. Recall that $\eta=\mathcal{E}_{p}(h)=-\Delta_{p}h(a)=\Delta_{p}h(z)$. Then for any $c\in{(0,1)}$, $r\in{[0,\eta)}$, we have that: \begin{enumerate}
        \item $\mathcal{L}_{c}^{\ast}(h)$ is a simple directed loop in $G^{\ast}$, separating $a$ and $z$. 
        \item $\mathcal{L}_{r}(\widetilde{h})$ is a simple path in $G$ from $a$ to $z$.  
        \item We say that the level sets $\mathcal{L}_{c}^{\ast}(h)$ and $\mathcal{L}_{r}(\widetilde{h})$ \emph{cross} if there is a primal edge in $\mathcal{L}_{r}(\widetilde{h})$ whose corresponding dual edge is in $\mathcal{L}_{c}^{\ast}(h)$. Then for any $c\in{(0,1)}$, $r\in{[0,\eta)}$, $\mathcal{L}_{c}^{\ast}(h)$ and $\mathcal{L}_{r}(\widetilde{h})$ have exactly one crossing. 
    \end{enumerate}  
\end{lem}
Just as in the continuum, the discrete level sets of $h$ are simple closed curves and the discrete level sets of $\widetilde{h}$ are simple paths. Furthermore, level sets of $h$ and level sets of $\widetilde{h}$ have exactly one point of intersection. In the continuum, this is exactly what it means for the function $z\mapsto(h(z),\widetilde{h}(z))$ to be injective. On a discrete level, this will tell us that the rectangles in our $p$-harmonic tiling do not overlap.  
\begin{proof}
    (Of Lemma \ref{lemma: level set combinatorics}.) For $c\in{(0,1)}$,  define:
    \begin{align*}
        A:=\{x\in{V}:h(x)<c\}, && B:=\{x\in{V}: h(x)\geq{c}\}
    \end{align*}
    Because $h$ is harmonic, $A$ and $B$ are both connected. The edges between $A$ and $B$ are precisely the edge in $\mathcal{L}_{c}(h)$, with orientations forgotten. Deleting them separates a and z. Restoring even one of them reconnects the graph. Hence, $\mathcal{L}_{c}(h)$ is a minimal $a$-$z$ cut and so its dual, $\mathcal{L}_{c}^{\ast}(h)$ is a simple cycle. Each primal edge of $\mathcal{L}_{c}(h)$ is oriented from $A$ to $B$. Since both sides are connected, $A$ and $B$ lie on opposite sides of the cycle. Our orientation puts $A$ on the right of every dual edge, and $B$ on the left, so the cycle is consistently oriented and separates $a$ from $z$. See Figure~\ref{fig:level-set}.
\begin{figure}[htbp]
\centering
\begin{tikzpicture}
\draw[pzcirc, figB] (0.000,0.000) circle (2.565);
\draw[pprimal] (0.000,0.000) -- (-0.033,0.949);
\draw[pprimal] (0.000,0.000) -- (-0.846,-0.529);
\draw[pprimal] (0.000,0.000) -- (0.765,-0.478);
\draw[pprimal] (-0.033,0.949) -- (-1.611,1.007);
\draw[pprimal] (-0.846,-0.529) -- (-1.611,1.007);
\draw[pprimal] (-0.846,-0.529) -- (-0.666,-1.830);
\draw[pprimal] (0.765,-0.478) -- (-0.666,-1.830);
\draw[pprimal] (1.678,0.892) -- (2.265,1.204);
\draw[pprimal] (0.068,1.946) -- (0.090,2.563);
\draw[pprimal] (0.950,-1.645) -- (1.283,-2.221);
\draw[line width=1.3pt, black, midarrow=0.6] (-0.033,0.949) -- (0.068,1.946);
\draw[line width=1.3pt, black, midarrow=0.6] (0.765,-0.478) -- (0.950,-1.645);
\draw[line width=1.3pt, black, midarrow=0.6] (0.765,-0.478) -- (1.678,0.892);
\draw[line width=1.3pt, black, midarrow=0.6] (-1.611,1.007) -- (-2.175,1.359);
\draw[line width=1.3pt, black, midarrow=0.6] (-0.666,-1.830) -- (-0.877,-2.410);
\draw[line width=1.5pt, figLevel, midarrow=0.85] plot[smooth, tension=0.7] coordinates {(-0.848,1.678) (0.017,1.448) (0.843,1.161)};
\draw[line width=1.5pt, figLevel, midarrow=0.85] plot[smooth, tension=0.7] coordinates {(1.709,-0.505) (0.858,-1.062) (0.255,-1.806)};
\draw[line width=1.5pt, figLevel, midarrow=0.85] plot[smooth, tension=0.7] coordinates {(0.843,1.161) (1.221,0.207) (1.709,-0.505)};
\draw[line width=1.5pt, figLevel, midarrow=0.85] plot[smooth, tension=0.7] coordinates {(-1.649,-0.570) (-1.893,1.183) (-0.848,1.678)};
\draw[line width=1.5pt, figLevel, midarrow=0.85] plot[smooth, tension=0.7] coordinates {(0.255,-1.806) (-0.772,-2.120) (-1.649,-0.570)};
\node[pdvtx, draw=figLevel, fill=figLevel!25, line width=0.8pt] at (0.843,1.161) {};
\node[pdvtx, draw=figLevel, fill=figLevel!25, line width=0.8pt] at (-0.848,1.678) {};
\node[pdvtx, draw=figLevel, fill=figLevel!25, line width=0.8pt] at (-1.649,-0.570) {};
\node[pdvtx, draw=figLevel, fill=figLevel!25, line width=0.8pt] at (0.255,-1.806) {};
\node[pdvtx, draw=figLevel, fill=figLevel!25, line width=0.8pt] at (1.709,-0.505) {};
\fill[figA] (0.000,0.000) circle (2.1pt);
\fill[figA] (-0.033,0.949) circle (2.1pt);
\fill[figA] (-0.846,-0.529) circle (2.1pt);
\fill[figA] (0.765,-0.478) circle (2.1pt);
\fill[figB] (1.678,0.892) circle (2.1pt);
\fill[figB] (0.068,1.946) circle (2.1pt);
\fill[figA] (-1.611,1.007) circle (2.1pt);
\fill[figA] (-0.666,-1.830) circle (2.1pt);
\fill[figB] (0.950,-1.645) circle (2.1pt);
\node[font=\small, above right=-1pt] at (0.000,0.000) {$a$};
\node[font=\small, figB] at (1.345,2.530) {$z$};
\node[font=\small, figLevel] at (-1.780,-1.420) {$\mathcal L^{\ast}_{c}(h)$};
\node[font=\small] at (0,-3.05) {(a)};
\filldraw[ptile] (4.100,-2.600) rectangle (5.963,-0.561);
\filldraw[ptile] (5.963,-2.600) rectangle (7.703,-0.628);
\filldraw[ptile] (7.703,-2.600) rectangle (10.100,-0.287);
\filldraw[ptile, fill=figLevel!12] (4.100,-0.561) rectangle (5.218,1.020);
\filldraw[ptile] (5.218,-0.561) rectangle (5.963,0.728);
\filldraw[ptile] (5.963,-0.628) rectangle (6.787,0.728);
\filldraw[ptile] (6.787,-0.628) rectangle (7.703,0.802);
\filldraw[ptile] (7.703,-0.287) rectangle (8.234,0.802);
\filldraw[ptile, fill=figLevel!12] (8.234,-0.287) rectangle (9.167,1.157);
\filldraw[ptile, fill=figLevel!12] (9.167,-0.287) rectangle (10.100,1.157);
\filldraw[ptile] (9.167,1.157) rectangle (10.100,2.600);
\filldraw[ptile] (4.100,1.020) rectangle (5.218,2.600);
\filldraw[ptile, fill=figLevel!12] (5.218,0.728) rectangle (6.787,2.600);
\filldraw[ptile, fill=figLevel!12] (6.787,0.802) rectangle (8.234,2.600);
\filldraw[ptile] (8.234,1.157) rectangle (9.167,2.600);
\draw[pframe] (4.100,-2.600) -- (10.100,-2.600);
\draw[pframe] (4.100,2.600) -- (10.100,2.600);
\draw[cylside] (4.100,-2.600) -- (4.100,2.600);
\draw[cylside] (10.100,-2.600) -- (10.100,2.600);
\node[left, font=\footnotesize] at (4.100,-2.600) {$h(a)=0$};
\node[left, font=\footnotesize] at (4.100,2.600) {$h(z)=1$};
\node[below, font=\footnotesize] at (4.100,-2.600) {$0$};
\node[below, font=\footnotesize] at (10.100,-2.600) {$\eta$};
\draw[-{Stealth[length=4pt]}, line width=0.5pt] (4.100,-0.120) -- (4.100,0.120);
\draw[-{Stealth[length=4pt]}, line width=0.5pt] (10.100,-0.120) -- (10.100,0.120);
\draw[pvseg, figA] (4.100,-2.600) -- (10.100,-2.600);
\draw[pvseg, figB] (4.100,2.600) -- (10.100,2.600);
\draw[pvseg, figA] (4.100,-0.561) -- (5.963,-0.561);
\draw[pvseg, figA] (5.963,-0.628) -- (7.703,-0.628);
\draw[pvseg, figA] (7.703,-0.287) -- (10.100,-0.287);
\draw[pvseg, figB] (9.167,1.157) -- (10.100,1.157);
\draw[pvseg, figB] (4.100,1.020) -- (5.218,1.020);
\draw[pvseg, figA] (5.218,0.728) -- (6.787,0.728);
\draw[pvseg, figA] (6.787,0.802) -- (8.234,0.802);
\draw[pvseg, figB] (8.234,1.157) -- (9.167,1.157);
\draw[line width=1.3pt, figLevel, postaction={decorate}, decoration={markings, mark=at position 0.2 with {\arrow{Stealth[length=6pt,width=5pt]}}, mark=at position 0.5 with {\arrow{Stealth[length=6pt,width=5pt]}}, mark=at position 0.8 with {\arrow{Stealth[length=6pt,width=5pt]}}}] (10.100,0.936) -- (4.100,0.936);
\node[font=\footnotesize, figLevel, left] at (4.100,0.936) {$c$};
\node[font=\small] at (7.100,-3.05) {(b)};
\end{tikzpicture}
\caption{The level set $\mathcal{L}_{c}^{\ast}(h)$ for the map of Figure~\ref{fig:tile-definition}, with $c$ strictly between two values of $h$. (a)~Vertices of $A=\{h<c\}$ are blue and vertices of $B=\{h\geq c\}$ are orange (the sink $z\in B$ is the outer circle). The edges of $\mathcal{L}_{c}(h)$ (thick, oriented from $A$ to $B$) form a minimal $a$-$z$ cut, and their duals form the simple cycle $\mathcal{L}_{c}^{\ast}(h)$ (red), oriented so that $A$ lies on its right. (b)~In the tiling, $\mathcal{L}_{c}^{\ast}(h)$ becomes the horizontal circle at height $c$. It meets exactly the tiles of the edges of $\mathcal{L}_{c}(h)$ (shaded), with the segments of the vertices of $A$ below it and those of $B$ above it. Traversing $\mathcal{L}_{c}^{\ast}(h)$ in its orientation corresponds to moving to the left.}
\label{fig:level-set}
\end{figure}
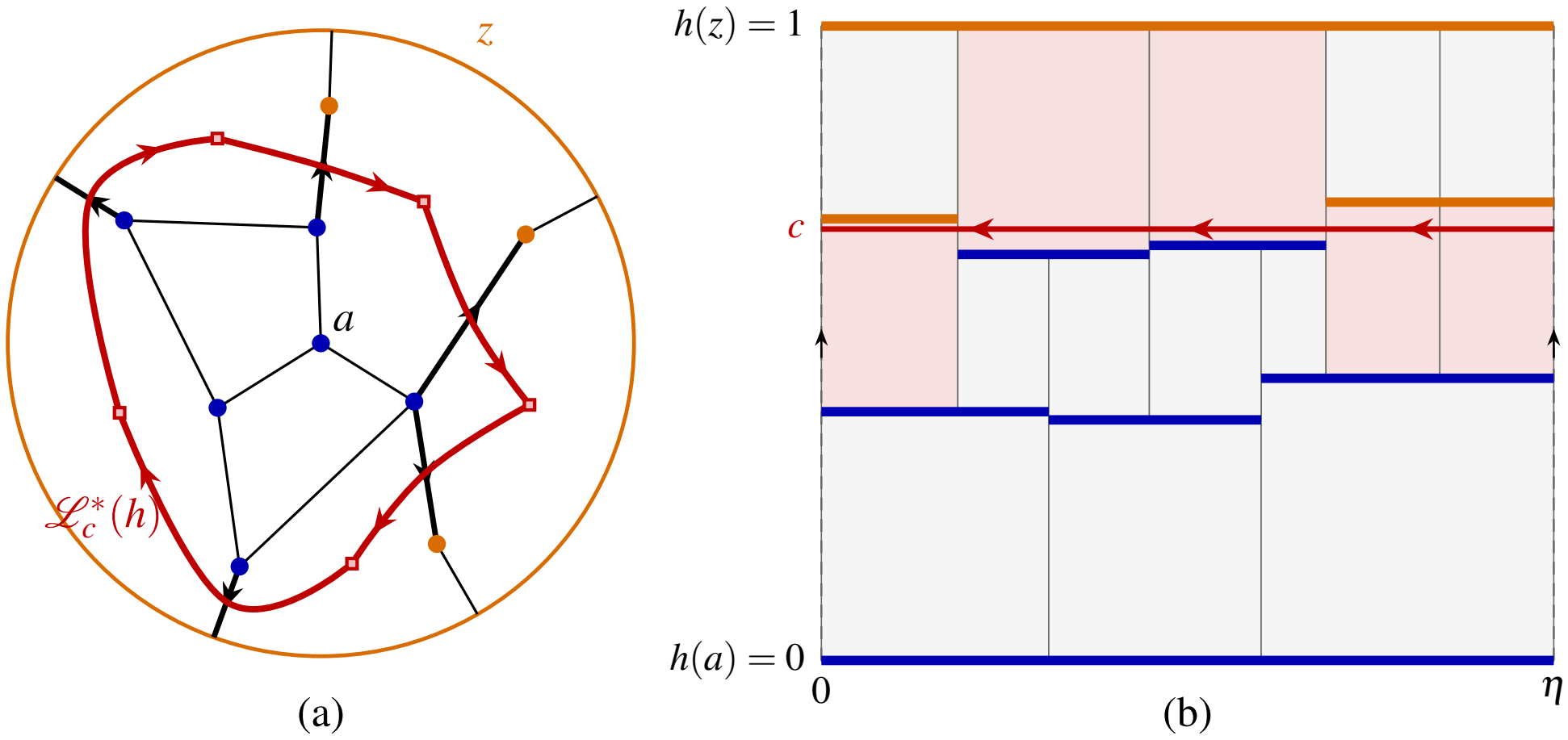

    Suppose $(x,y)\in{\vec{E}}$ and $(u,v)\in\vec{E}^{\ast}$ is a dual directed edge to $(x,y)$, oriented so that $(u,v)$ crosses $(x,y)$ from right to left. Let $\widetilde{H}_{r}(u)$ and $\widetilde{H}_{r}(u)$ be the representatives of $\widetilde{h}(u)$ and $\widetilde{h}(v)$ in $[r,r+\eta)$. By the $p$-Cauchy-Riemann equation (\ref{eqn: p-Cauchy-Riemann}), 
    \begin{equation}
    \label{eqn: flow}
        \theta_r(x,y):=\frac{|h(y)-h(x)|^{p-2}(h(y)-h(x))+\widetilde{H}_r(u)-\widetilde{H}_r(v)}{\eta}
        =\mathbf{1}_{\{(x,y)\in \mathcal{L}_{r}(\widetilde{h})\}}-\mathbf{1}_{\{(y,x)\in \mathcal{L}_{r}(\widetilde{h})\}},
    \end{equation}
    Because $h$ is $p$-harmonic on $V\setminus{\{a,z\}}$ and $\widetilde{H}_{r}$ is locally a $q$-harmonic conjugate for $h$, 
    \begin{equation*}
        \sum_{y:y\sim{x}}\theta_{r}(x,y)=\mathbf{1}_{\{x=a\}}-\mathbf{1}_{\{x=z\}}.
    \end{equation*}
    Thus, the edges of $\mathcal{L}_{r}(\widetilde{h})$ carry an integral unit flow from $a$ to $z$.  Any integer flow can be written as a weighted sum of simple $a$-$z$ paths and simple directed cycles, with positive integer weights. Because $h$ increases along edges of $\mathcal{L}_{r}(\widetilde{h})$, there can be no directed cycles. Because $\theta_{r}$ is a unit flow, it follows that $\mathcal{L}_{r}(\widetilde{h})$ is a simple path from $a$ to $z$ in $G$. 

    Since $\mathcal{L}_{c}(\widetilde{h})$ separates $a$ and $z$ and $\mathcal{L}_{r}(\widetilde{h})$ is a simple path from $a$ to $z$ in $G$, the level sets $\mathcal{L}_{c}^{\ast}(h)$ and $\mathcal{L}_{r}(\widetilde{h})$ must have at least one crossing. On the other hand, because $h$ is nondecreasing along $\mathcal{L}_{r}(\widetilde{h})$, it can only cross $\mathcal{L}_{c}^{\ast}(h)$ once.
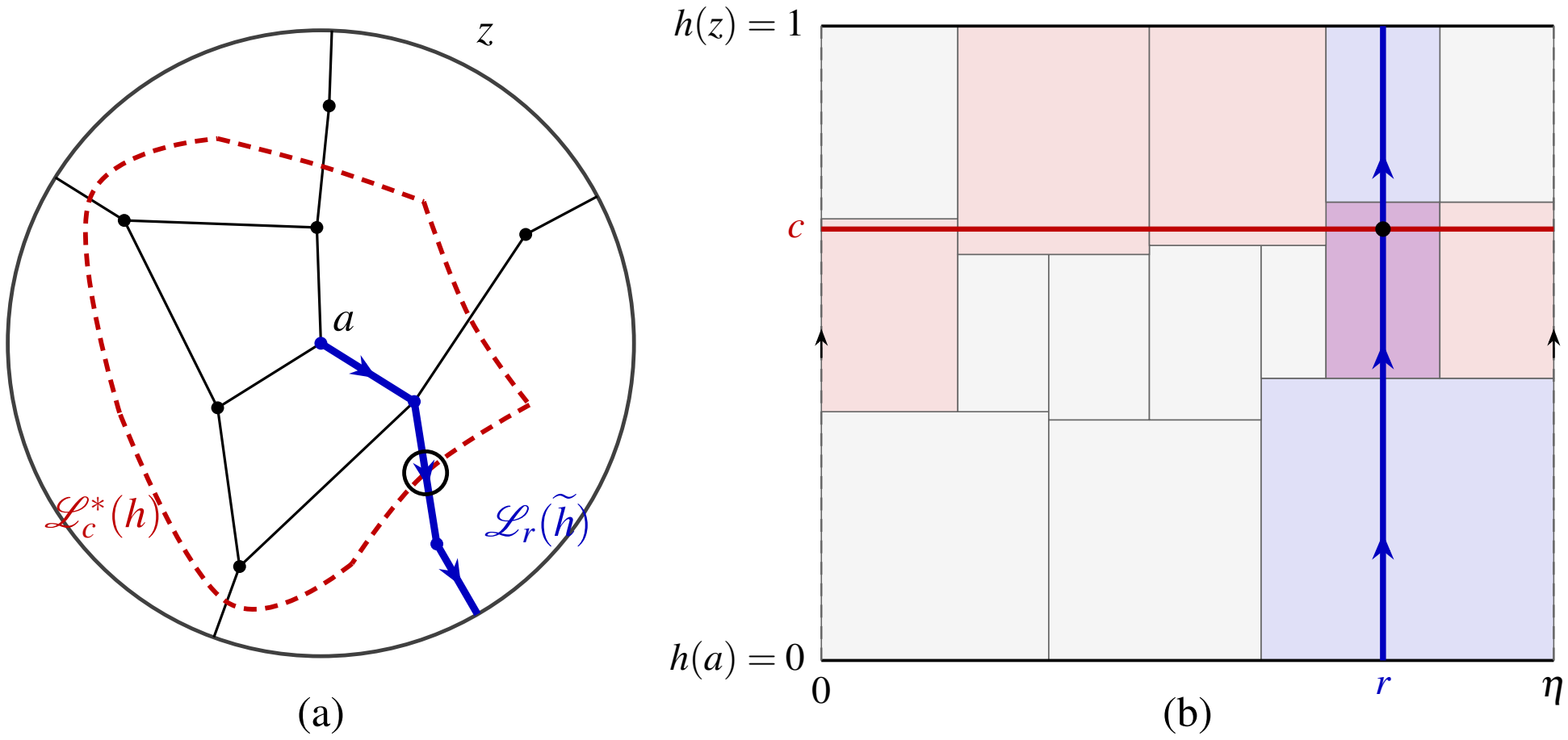
\begin{figure}[htbp]
\centering
\begin{tikzpicture}
\draw[pzcirc] (0.000,0.000) circle (2.565);
\draw[pprimal] (0.000,0.000) -- (-0.033,0.949);
\draw[pprimal] (0.000,0.000) -- (-0.846,-0.529);
\draw[pprimal] (-0.033,0.949) -- (0.068,1.946);
\draw[pprimal] (-0.033,0.949) -- (-1.611,1.007);
\draw[pprimal] (-0.846,-0.529) -- (-1.611,1.007);
\draw[pprimal] (-0.846,-0.529) -- (-0.666,-1.830);
\draw[pprimal] (0.765,-0.478) -- (-0.666,-1.830);
\draw[pprimal] (0.765,-0.478) -- (1.678,0.892);
\draw[pprimal] (1.678,0.892) -- (2.265,1.204);
\draw[pprimal] (0.068,1.946) -- (0.090,2.563);
\draw[pprimal] (-1.611,1.007) -- (-2.175,1.359);
\draw[pprimal] (-0.666,-1.830) -- (-0.877,-2.410);
\draw[line width=1.1pt, figLevel, densely dashed] plot[smooth, tension=0.7] coordinates {(-0.848,1.678) (0.017,1.448) (0.843,1.161)};
\draw[line width=1.1pt, figLevel, densely dashed] plot[smooth, tension=0.7] coordinates {(1.709,-0.505) (0.858,-1.062) (0.255,-1.806)};
\draw[line width=1.1pt, figLevel, densely dashed] plot[smooth, tension=0.7] coordinates {(0.843,1.161) (1.221,0.207) (1.709,-0.505)};
\draw[line width=1.1pt, figLevel, densely dashed] plot[smooth, tension=0.7] coordinates {(-1.649,-0.570) (-1.893,1.183) (-0.848,1.678)};
\draw[line width=1.1pt, figLevel, densely dashed] plot[smooth, tension=0.7] coordinates {(0.255,-1.806) (-0.772,-2.120) (-1.649,-0.570)};
\draw[line width=1.7pt, figPath, midarrow=0.6] (0.000,0.000) -- (0.765,-0.478);
\draw[line width=1.7pt, figPath, midarrow=0.6] (0.765,-0.478) -- (0.950,-1.645);
\draw[line width=1.7pt, figPath, midarrow=0.6] (0.950,-1.645) -- (1.283,-2.221);
\fill[figPath] (0.000,0.000) circle (1.5pt);
\fill[pvtx] (-0.033,0.949) circle (1.5pt);
\fill[pvtx] (-0.846,-0.529) circle (1.5pt);
\fill[figPath] (0.765,-0.478) circle (1.5pt);
\fill[pvtx] (1.678,0.892) circle (1.5pt);
\fill[pvtx] (0.068,1.946) circle (1.5pt);
\fill[pvtx] (-1.611,1.007) circle (1.5pt);
\fill[pvtx] (-0.666,-1.830) circle (1.5pt);
\fill[figPath] (0.950,-1.645) circle (1.5pt);
\draw[line width=0.9pt, black] (0.858,-1.062) circle (5pt);
\node[font=\small, above right=-1pt] at (0.000,0.000) {$a$};
\node[font=\small] at (1.345,2.530) {$z$};
\node[font=\small, figPath] at (1.780,-1.450) {$\mathcal L_{r}(\widetilde h)$};
\node[font=\small, figLevel] at (-1.780,-1.420) {$\mathcal L^{\ast}_{c}(h)$};
\node[font=\small] at (0,-3.05) {(a)};
\filldraw[ptile] (4.100,-2.600) rectangle (5.963,-0.561);
\filldraw[ptile] (5.963,-2.600) rectangle (7.703,-0.628);
\filldraw[ptile, fill=figPath!12] (7.703,-2.600) rectangle (10.100,-0.287);
\filldraw[ptile, fill=figLevel!12] (4.100,-0.561) rectangle (5.218,1.020);
\filldraw[ptile] (5.218,-0.561) rectangle (5.963,0.728);
\filldraw[ptile] (5.963,-0.628) rectangle (6.787,0.728);
\filldraw[ptile] (6.787,-0.628) rectangle (7.703,0.802);
\filldraw[ptile] (7.703,-0.287) rectangle (8.234,0.802);
\filldraw[ptile, fill=violet!30] (8.234,-0.287) rectangle (9.167,1.157);
\filldraw[ptile, fill=figLevel!12] (9.167,-0.287) rectangle (10.100,1.157);
\filldraw[ptile] (9.167,1.157) rectangle (10.100,2.600);
\filldraw[ptile] (4.100,1.020) rectangle (5.218,2.600);
\filldraw[ptile, fill=figLevel!12] (5.218,0.728) rectangle (6.787,2.600);
\filldraw[ptile, fill=figLevel!12] (6.787,0.802) rectangle (8.234,2.600);
\filldraw[ptile, fill=figPath!12] (8.234,1.157) rectangle (9.167,2.600);
\draw[pframe] (4.100,-2.600) -- (10.100,-2.600);
\draw[pframe] (4.100,2.600) -- (10.100,2.600);
\draw[cylside] (4.100,-2.600) -- (4.100,2.600);
\draw[cylside] (10.100,-2.600) -- (10.100,2.600);
\node[left, font=\footnotesize] at (4.100,-2.600) {$h(a)=0$};
\node[left, font=\footnotesize] at (4.100,2.600) {$h(z)=1$};
\node[below, font=\footnotesize] at (4.100,-2.600) {$0$};
\node[below, font=\footnotesize] at (10.100,-2.600) {$\eta$};
\draw[-{Stealth[length=4pt]}, line width=0.5pt] (4.100,-0.120) -- (4.100,0.120);
\draw[-{Stealth[length=4pt]}, line width=0.5pt] (10.100,-0.120) -- (10.100,0.120);
\draw[line width=1.2pt, figLevel] (4.100,0.936) -- (10.100,0.936);
\draw[line width=1.4pt, figPath, postaction={decorate}, decoration={markings, mark=at position 0.2 with {\arrow{Stealth[length=6pt,width=5pt]}}, mark=at position 0.5 with {\arrow{Stealth[length=6pt,width=5pt]}}, mark=at position 0.8 with {\arrow{Stealth[length=6pt,width=5pt]}}}] (8.701,-2.600) -- (8.701,2.600);
\fill[black] (8.701,0.936) circle (1.8pt);
\node[font=\footnotesize, figLevel, left] at (4.100,0.936) {$c$};
\node[font=\footnotesize, figPath, below] at (8.701,-2.600) {$r$};
\node[font=\small] at (7.100,-3.05) {(b)};
\end{tikzpicture}
\caption{Parts (2) and (3) of Lemma~\ref{lemma: level set combinatorics} for the map of Figure~\ref{fig:tile-definition}. (a)~For generic $r$, the edges of $\mathcal{L}_{r}(\widetilde{h})$, which carry the unit flow $\theta_r$ of \eqref{eqn: flow}, form a simple path from $a$ to $z$ (blue) along which $h$ increases. It crosses the cycle $\mathcal{L}_{c}^{\ast}(h)$ of Figure~\ref{fig:level-set} (dashed) exactly once (circled). (b)~In the tiling, $\mathcal{L}_{r}(\widetilde{h})$ corresponds to the vertical segment $\{r\}\times[0,1]$, which passes through the tiles of its edges (blue), and the unique crossing is the tile containing $(r,c)$. This is the reason the tiles have disjoint interiors in part (1) of Theorem~\ref{thm: finite tiling theorem}.}
\label{fig:level-crossing}
\end{figure}
    \end{proof}
    Having proven Lemma \ref{lemma: level set combinatorics}, Theorem \ref{thm: finite tiling theorem} immediately follows. 
    \begin{proof}
        (Of Theorem \ref{thm: finite tiling theorem}.) Suppose $(c,r)$ lies in the interior of a rectangle $R_{e}$ in our tiling. Then the edge $e$ corresponds to a crossing of the level lines $\mathcal{L}_{c}^{\ast}(h)$ and $\mathcal{L}_{r}(\widetilde{h})$.By Lemma \ref{lemma: level set combinatorics}, any pair of level sets has exactly one crossing. Hence, the rectangles in our tiling have disjoint interiors. This proves (1).
        
        Using (\ref{eqn: p-Cauchy-Riemann}) and (\ref{eqn: eta is exactly the energy}), the total area of the rectangles in our tiling is: 
        \begin{equation*}
            \sum_{e\in{E}}\text{Area}(R_{e})= \sum_{e\in{E}}\text{height}(R_{e})\cdot{\text{width}(R_{e})}=\frac{1}{2}\sum_{(x,y)\in{\vec{E}}}|h(y)-h(x)|\cdot{|h(y)-h(x)|^{p-1}}=\mathcal{E}_{p}(h)=\eta
        \end{equation*}
        which is exactly the area of the cylinder $(\mathbb{R}/\eta\mathbb{Z})\times{[0,1]}$ that contains all of our tiles. Combined with (1), it follows that $\bigcup_{e\in{E}}R_{e}=(\mathbb{R}/\eta\mathbb{Z})\times{[0,1]}$.

        For (3), list the edges incident to $v\in{V\setminus{\{a,z\}}}$ in cyclic order. The intervals $I_{e}$ of two consecutive edges both contain $\widetilde{h}(w)$, where $w$ is the face between them. Hence, $I_{v}$ is connected. Additionally, for every $r\in I_v\setminus\widetilde{h}(V^{*})$, the path $\mathcal {L}_{r}(\widetilde h)$ passes through $v$. By Lemma \ref{lemma: level set combinatorics}, $\mathcal {L}_{r}(\widetilde h)$ is a simple path from $a$ to $z$ along which $h$ is strictly increasing. Consequently, it enters $v$ from a vertex of smaller height and leaves $v$ for a vertex of greater height. Both of the corresponding intervals contain $r$. Thus
        \begin{equation*}
            I_v\setminus\widetilde h(V^{\ast})
\subseteq
\left(\bigcup_{e\in\vec E_{+}(v)}I_e\right)
\bigcap
\left(\bigcup_{e\in\vec E_{-}(v)}I_e\right)
\subseteq I_{v}.
        \end{equation*}

        If $I_{v}$ is not a singleton, the left-hand side is dense in $I_v$. Since both unions are closed, the desired equalities follow. If \(I_v\) is a singleton, every incident edge has zero height and belongs to both classes. The proof of (4) follows by an analogous argument.
    \end{proof}

    \section{$p$-Harmonic tilings for infinite graphs}
    \label{sec: p-harmonic tilings for infinite graphs}
    Recall that for any connected graph $G=(V,E)$, possibly infinite, its capacity with respect to some vertex $o\in{V}$ is given by: 
    \begin{equation}
    \label{eqn: definition of p-capacity}
        \capop_{p}(o):=\{\mathcal{E}_{p}(f):f:V\rightarrow{\mathbb{R}}\text{ has finite support and }f(o)=1\}.
    \end{equation}
    A graph is $p$-parabolic if $\capop_{p}(o)=0$. If $\capop_{p}(G)>0$, we say that it is $p$-nonparabolic. As our nomenclature suggests, $p$-parabolicity/$p$-nonparabolicity is independent of our choice of vertex $o$. Given a graph $G=(V,E)$ and $A\subseteq{V}$, $G-A$ is the subgraph of $G$ formed by removing all of the vertices of $A$ and all of the edges of $G$ with at least one endpoint in $A$. For any vertex set $B\subseteq{V}$, let $G[B]$ be the subgraph of $G$ induced by $B$. We say that a connected, locally finite graph $G=(V,E)$ is \emph{uniquely $p$-absorbing} if for any finite set $A\subseteq{V}$, if $B_{1}, B_{2}, ..., B_{m}$ are the connected components of $G-A$, then there is a unique index $i$ such that $G[B_{i}]$ is $p$-nonparabolic. In particular, taking $A=\emptyset$, we see that any uniquely $p$-absorbing graph is $p$-nonparabolic. Informally, a uniquely $p$-absorbing graph is an infinite graph with a unique $p$-nonparabolic end. Our interest in uniquely $p$-absorbing graphs stems from the fact that they admit $p$-harmonic tilings, similar to the $p$-harmonic tilings for finite graphs in Section \ref{sec: p-harmonic tilings for finite graphs}. However, in order to define the corresponding $p$-harmonic tilings, we first need to introduce some concepts from nonlinear potential theory. 

    Given a connected graph $G=(V,E)$ with a distinguished vertex $o\in{V}$, let $\mathcal{D}_{p}(G)$ be the space of functions of finite $p$-energy with the norm: 
    \begin{equation*}
        \|f\|_{\mathcal{D}_{p}(G)}:=|f(o)|+\mathcal{E}_{p}(f)^{1/p}.
    \end{equation*}
    Let $\mathcal{D}_{p,0}(G)$ be the closure of the space of functions of finite support with respect to this norm. 
    \begin{lem}
    \label{lem: p-potential for infinite graphs}
        Suppose $p>1$. If $G$ is $p$-nonparabolic, then there exists a unique function $g\in{\mathcal{D}_{p,0}(G)}$ such that $g(o)=1$ and $\mathcal{E}_{p}(g)=\capop_{p}(o)$. Furthermore, this function satisfies $\Delta_{p}g(x)=-\capop_{p}(o)\mathbf{1}_{\{x=o\}}$.
    \end{lem}
    \begin{proof}
        Let $\eta=\capop_{p}(o)$. Suppose $(\chi_{n})_{n\geq{1}}$ is a sequence of functions of finite support such that $\chi_{n}(o)=1$ for all $n$ and $\mathcal{E}_{p}(\chi_{n})\rightarrow{\eta}>0$ as $n\rightarrow{\infty}$. If $p\geq{2}$, Clarkson's inequality for $L^{p}$ norms when $p\geq{2}$ tell us that: 
        \begin{equation*}
            \mathcal{E}_{p}(\chi_{n}-\chi_{m})\leq{2^{p}\left(\frac{\mathcal{E}_{p}(\chi_{n})}{2}+\frac{\mathcal{E}_{p}(\chi_{m})}{2}-\mathcal{E}_{p}\left(\frac{\chi_{n}+\chi_{m}}{2}\right)\right)}\leq{2^{p}\left(\frac{\mathcal{E}_{p}(\chi_{n})}{2}+\frac{\mathcal{E}_{p}(\chi_{m})}{2}-\eta\right)}.
        \end{equation*}
        Letting $m,n\rightarrow{\infty}$, the far right hand side of this inequality tends to $0$. Hence, the sequence $(\chi_{n})_{n\geq{1}}$ is Cauchy in $\mathcal{D}_{p}(G)$ and so converges to a limit $g\in{\mathcal{D}_{p,0}(G)}$ both pointwise and in $\mathcal{D}_{p}(G)$. This limit satisfies $\mathcal{E}_{p}(g)=\eta$. A routine calculus of variations argument tells us that $g$ is $p$-harmonic on $V\setminus{\{o\}}$ and at $o$, $\Delta_{p}g(o)=-\eta$.  
    \end{proof}
    From here, what we want to say is that for an infinite $p$-nonparabolic graph, we can construct a $p$-harmonic tiling the same way we constructed such a tiling in the finite case, using $h=1-g$ and its $q$-harmonic conjugate, which we define via Equation (\ref{eqn: p-Cauchy-Riemann}). The problem is that for a general planar, $p$-nonparabolic graph, Equation (\ref{eqn: p-Cauchy-Riemann}) does not uniquely specify $\widetilde{h}$ up to a global additive constant and an additive multiple of $\eta$. Via the construction in (\ref{eqn: p-harmonic tiling definition}) we may still get something you could call a tiling, but it won't be a tiling of a cylinder. This is why we need to add the condition that $G$ is uniquely $p$-absorbing.

    \begin{lem}
    \label{lem: uniquely p-absorbing means you have a q-harmonic conjugate} Fix $p>1$ and let $G=(V,E)$ be a connected, uniquely $p$-absorbing planar graph. Let $g$ be the unique function in $\mathcal{D}_{p,0}(G)$ such that $g(o)=1$ that has minimal $p$-energy. Let $h=1-g$. Recall that $\mathcal{E}_{p}(h)=\mathcal{E}_{p}(g)=\capop_{p}(o)=\eta$. Then $h$ has a well-defined $q$-harmonic conjugate $\widetilde{h}:V^{\ast}\rightarrow{\mathbb{R}/\eta\mathbb{Z}}$, where $q=\frac{p}{p-1}$ is the conjugate exponent of $p$. Up to an additive constant, $\widetilde{h}$ is the unique function satisfying: 
\begin{equation}
\label{eqn: p-Cauchy-Riemann (infinite case)}
    \widetilde{h}(w)-\widetilde{h}(v)=|h(y)-h(x)|^{p-2}(h(y)-h(x)),
\end{equation} 
for any primal directed edge $(x,y)$ with corresponding dual directed edge $(u,v)$, oriented so that $(u,v)$ crosses $(x,y)$ from right to left. 
    \end{lem}
    \begin{proof}
        To show that (\ref{eqn: p-Cauchy-Riemann (infinite case)}) uniquely specifies $\widetilde{h}:V^{\ast}\rightarrow{\mathbb{R}/\eta\mathbb{Z}}$, it suffices to show that $d\widetilde{h}$ integrates to an integer multiple of $\eta$ over any simple directed cycle in $G^{\ast}$. In fact, we will show that this integral is $0$ unless this cycle separates $o$ from the unique $p$-nonparabolic end, in which case the integral is $\pm\eta$, depending on the orientation.
        
        Suppose $\gamma$ is a simple directed cycle in $G^{\ast}$, oriented counterclockwise. Let $\beta$ be the set of primal edges of $G$ that are dual to edges of $\gamma$, oriented so that if $e^{\ast}\in{\gamma}$, the corresponding primal edge $e\in{\beta}$ crosses $e^{\ast}$ from left to right. Using (\ref{eqn: p-Cauchy-Riemann (infinite case)}), to show that $d\widetilde{h}$ integrates to one of $0, \eta$, or $-\eta$ over $\gamma$, it suffices to show that: 
        \begin{equation*}
            \left(\sum_{(x,y)\in{\beta}}|h(y)-h(x)|^{p-2}(h(y)-h(x))\right)\in{\{-\eta,0,\eta\}}.
        \end{equation*}
        Because $G$ is planar, $\gamma$ splits $G$ into two connected components. Let $D$ be the connected component containing the vertices that lie immediately to the left of $\gamma$, with respect to the orientation of $\gamma$. Let $K$ be a large finite subset of $D$ that contains all the vertices $x\in{D}$ that are an endpoint of some edge in $\beta$. Let $\mathcal{K}$ be the set of connected components of $G\setminus{K}$ contained in $D$. For any $U\in{\mathcal{K}}$, define
        \begin{equation*}
            \Phi(U):=\sum_{x\in{K},y\in{U}}|h(y)-h(x)|^{p-2}(h(y)-h(x)).
        \end{equation*}
        Because $h$ is $p$-harmonic,
        \begin{equation*}
            \sum_{(x,y)\in{\beta}}|h(y)-h(x)|^{p-2}(h(y)-h(x))=\eta\mathbf{1}_{\{o\in{D}\}}-\sum_{U\in{\mathcal{K}}}\Phi(U).
        \end{equation*}
        We claim that $\Phi(U)=0$ whenever $U\in{\mathcal{K}}$ is $p$-parabolic. Choose finitely supported functions $\chi_{n}$ on $U$ equal to $1$ at all vertices adjacent to $K$, with $\mathcal{E}_{p}(\chi_{n})\rightarrow{0}$. Since $h$ is $p$-harmonic on $U$, summation by parts gives
        \begin{equation*}
            0=\sum_{y\in{E}}\chi_{n}(y)\Delta_{p}h(y)=-\Phi(U)-\frac{1}{2}\sum_{(x,y)\in{\vec{E}[U]}}|h(y)-h(x)|^{p-2}(h(y)-h(x))(\chi_{n}(y)-\chi_{n}(x)).
        \end{equation*}
        By H\"older's inequality, $|\Phi(U)|\leq{\eta^{1/q}\mathcal{E}_{p}(\chi_{n})^{1/p}}\rightarrow{0}$.
        Hence the unique p-nonparabolic component $U^{\ast}$ of $G\setminus{K}$ carries all the flux, and so
        \begin{equation*}
            \sum_{(x,y)\in{\beta}}|h(y)-h(x)|^{p-2}(h(y)-h(x))=\eta[\mathbf{1}_{\{o\in{D}\}}-\mathbf{1}_{U^{\ast}\subseteq{D}}].
        \end{equation*}
        This completes the proof.
\begin{figure}[htbp]
\centering
\begin{tikzpicture}[>={Stealth[length=5pt,width=4pt]}]
\def\gammaone{(4.45,2.0) (3.95,3.65) (2.6,4.55) (1.15,4.3) (0.65,3.0) (0.95,1.55) (2.2,0.65) (3.65,0.6)}
\fill[black!3, rounded corners=12pt] (0,0) rectangle (12.2,5.3);
\fill[red!5] plot[smooth cycle, tension=0.7] coordinates {\gammaone};
\begin{scope}
  \clip plot[smooth cycle, tension=0.7] coordinates {\gammaone};
  \draw[line width=16pt, black!14] plot[smooth cycle, tension=0.7] coordinates {\gammaone};
\end{scope}
\fill[black!14] (1.75,3.15) circle (0.38);
\shade[inner color=white, outer color=black!40] (3.15,1.75) circle (0.32);
\shade[inner color=white, outer color=black!40] (6.75,4.2) circle (0.32);
\shade[inner color=white, outer color=black!40] (7.4,1.0) circle (0.32);
\shade[inner color=white, outer color=green!45!black] (10.25,2.7) circle (0.52);
\node[font=\scriptsize, align=center] at (10.25,1.05) {$p$-nonparabolic\\[-2pt] end};
\node[font=\scriptsize, black!70, align=center] at (7.4,0.42) {$p$-parabolic end};
\foreach \c/\d in {{(4.0,4.35)}/{(8.0,3.95)}, {(4.6,3.6)}/{(8.2,3.3)}, {(3.8,2.6)}/{(8.6,2.4)}, {(4.0,1.0)}/{(8.6,1.6)}}{
  \draw[->, black!45, line width=0.6pt] (1.75,3.15) .. controls \c and \d .. (9.75,2.75);
}
\fill (1.75,3.15) circle (1.8pt) node[above left=-1pt, font=\small] {$o$};
\draw[line width=1.4pt, red!75!black, postaction={decorate}, decoration={markings,
   mark=at position 0.06 with {\arrow{Stealth[length=6pt,width=5pt]}},
   mark=at position 0.40 with {\arrow{Stealth[length=6pt,width=5pt]}},
   mark=at position 0.72 with {\arrow{Stealth[length=6pt,width=5pt]}}}]
   plot[smooth cycle, tension=0.7] coordinates {\gammaone};
\node[font=\small, red!75!black] at (0.45,4.75) {$\gamma_1$};
\node[font=\small] at (2.45,2.45) {$D$};
\node[font=\small] at (1.08,2.3) {$K$};
\node[font=\scriptsize, align=center] at (3.15,1.12) {$\Phi(U)=0$};
\draw[line width=1.4pt, blue!70!black, postaction={decorate}, decoration={markings,
   mark=at position 0.25 with {\arrow{Stealth[length=6pt,width=5pt]}},
   mark=at position 0.75 with {\arrow{Stealth[length=6pt,width=5pt]}}}] (6.75,4.2) circle (0.72);
\node[font=\small, blue!70!black] at (5.75,4.85) {$\gamma_2$};
\draw[line width=1.4pt, violet, postaction={decorate}, decoration={markings,
   mark=at position 0.25 with {\arrow{Stealth[length=6pt,width=5pt]}},
   mark=at position 0.75 with {\arrow{Stealth[length=6pt,width=5pt]}}}] (10.25,2.7) circle (1.15);
\node[font=\small, violet] at (11.65,4.0) {$\gamma_3$};
\node[font=\footnotesize, red!75!black, fill=white, inner sep=1.5pt, rounded corners=2pt] at (2.3,-0.42) {flux through $\gamma_1$: $\eta$};
\node[font=\footnotesize, blue!70!black, fill=white, inner sep=1.5pt, rounded corners=2pt] at (6.6,-0.42) {flux through $\gamma_2$: $0$};
\node[font=\footnotesize, violet, fill=white, inner sep=1.5pt, rounded corners=2pt] at (10.4,-0.42) {flux through $\gamma_3$: $-\eta$};
\end{tikzpicture}
\caption{The proof of Lemma~\ref{lem: uniquely p-absorbing means you have a q-harmonic conjugate}, schematically. Shaded discs represent ends of $G$; exactly one of them is $p$-nonparabolic, and the gray curves indicate the flow $|dh|^{p-2}dh$ leaving $o$. For a simple dual cycle $\gamma$, oriented counterclockwise, with interior $D$, the sum of $|dh|^{p-2}dh$ over the primal edges crossing $\gamma$ is the net flux out of $D$. The finite set $K\subseteq D$ (gray, shown for $\gamma_1$) contains the endpoints in $D$ of these edges. The $p$-parabolic components $U$ of $G\setminus K$ inside $D$ absorb no flux, $\Phi(U)=0$, so the whole flux $\eta$ leaving $o$ is carried by the unique $p$-nonparabolic component. Hence the flux through $\gamma_1$, $\gamma_2$ and $\gamma_3$ is $\eta$, $0$ and $-\eta$, and $d\widetilde{h}$ integrates to a multiple of $\eta$ around every cycle of $G^{\ast}$.}
\label{fig:flux-cycle}
\end{figure}
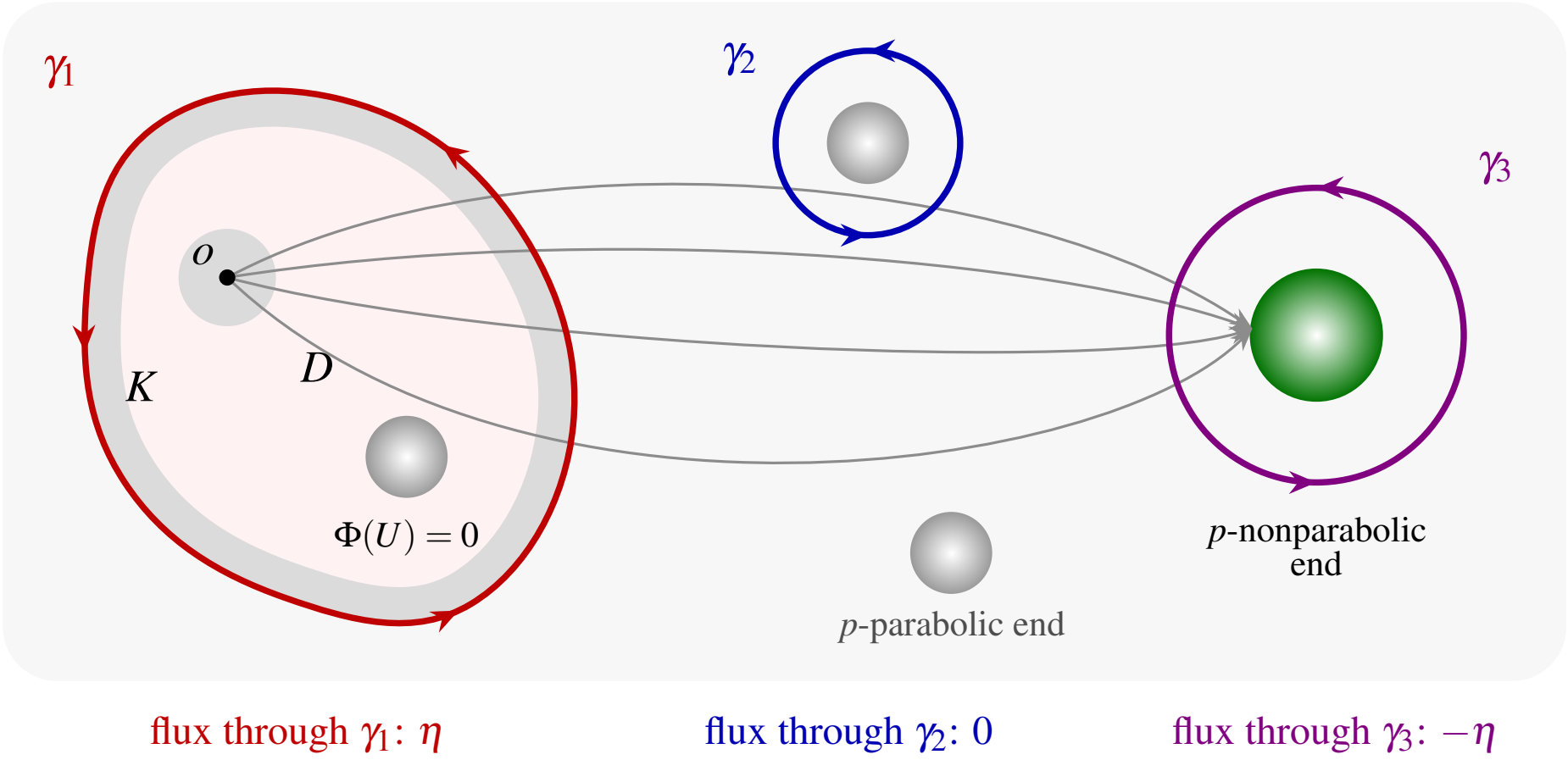
    \end{proof}
    Armed with this lemma, we are now ready to define the $p$-harmonic tiling of a connected, uniquely $p$-absorbing planar graph. 
    \begin{definition}
        ($p$-harmonic tilings for infinite planar graphs) Suppose $p>1$ and $G=(V,E)$ is a connected, planar, and uniquely $p$-absorbing graph with a distinguished root vertex $o\in{V}$. Let $g$ be the unique function in $\mathcal{D}_{p,0}(G)$ such that $g(o)=1$ with minimal $p$-energy. Let $h=1-g$ and let $\widetilde{h}:V^{\ast}\rightarrow{\mathbb{R}/\eta\mathbb{Z}}$ be the $q$-harmonic conjugate of $h$, where $\eta=\mathcal{E}_{p}(h)=\capop_{p}(G)$ and $q=\frac{p}{p-1}$. Then the \emph{$p$-harmonic tiling} of $G$ rooted at $o$ is the collection of rectangles $\mathcal{R}=(R_{e})_{e\in{E}}$ indexed by edges of $G$ so that if $e=\{x,y\}$ is a primal edge with corresponding dual edge $e^{\ast}=\{v,w\}$, $h(x)\leq{h(y)}$, and the directed edge $(x,y)$ crosses $(v,w)$ from left to right, then:
        \begin{equation*}
            R_{e}:=[\widetilde{h}(v),\widetilde{h}(w)]\times{[h(x),h(y)]}.
        \end{equation*}
    \end{definition}
    Just as for finite graphs, We frequently denote the interval $[\widetilde{h}(v),\widetilde{h}(w)]$ of our tiling, for a corresponding pair of primal and dual edges $\{x,y\}$ and $\{v,w\}$ as above by $I_{e}$ or $I_{e^{\ast}}$. Similarly, if we orient these edges, $I_{e}=I_{(x,y)}=I_{(y,x)}=I_{e^{\ast}}=I_{(v,w)}=I_{(w,v)}$.
    \begin{thm}
    \label{thm: infinite tiling theorem}
    (Infinite tiling theorem.) Suppose $p>1$ and $G=(V,E)$ is a planar, connected, locally finite, uniquely $p$-absorbing graph with distinguished root vertex $o\in{V}$. Let $\mathcal{R}=(R_{e})_{e\in{E}}$ be the corresponding $p$-harmonic tiling rooted at $o$. Then $\mathcal{R}$ is a tiling of the cylinder $(\mathbb{R}/\eta\mathbb{Z})\times{[0,1]}$, where $\eta=\mathcal{E}_{p}(h)=\capop_{p}(G)$. That is: 
    \begin{enumerate}
        \item For distinct edges $e_{1}, e_{2}\in{E}$, $R_{e_{1}}$ and $R_{e_{2}}$ have disjoint interiors. 
        \item For any vertex $v\in{V}$, define: 
        \begin{align*}
            I_{v}:=\bigcup_{e\in{E(v)}}I_{e}, && \vec{E}_{+}(v):=\{(v,y)\in\vec{E}:h(y)\geq{h(v)}\}, && \vec{E}_{-}(v):=\{(v,y)\in{\vec{E}}:h(y)<h(v)\}.
        \end{align*}
        Then $I_{v}$ is connected and:
        \begin{equation*}
            I_{v}=\bigcup_{e\in{\vec{E}_{+}(v)}}I_{e}=\bigcup_{e\in{\vec{E}_{-}(v)}}I_{e}.
        \end{equation*}
        for all $v\in{V\setminus{\{o\}}}$.
        \item For almost every $x\in{C}$, for every $t\in{[0,1)}$, the segment $\{x\}\times{[0,t]}$ is contained in the union of finitely many rectangles of $\mathcal{R}$.
    \end{enumerate}
\end{thm}

\begin{proof}
     For each $n\in{\mathbb{N}}$, let $V_{n}$ be the set of vertices of distance at most $n$ to the root. Because our graph is locally finite, for all $n\in{\mathbb{N}}$, the set $V_{n}$ is finite and $G\setminus{V_{n}}$ consists of finitely many infinite connected components, $U_{1}^{(n)}, U_{2}^{(n)}, ..., U_{m_{n}}^{(n)}$ and $U_{\ast}^{(n)}$, where $U_{\ast}^{(n)}$ is the unique $p$-nonparabolic component. For each $n\in{\mathbb{N}}$, form the new graph $\widetilde{G}_{n}$ by collapsing all of the vertices of $U_{\ast}$ to a single vertex $z_{\ast}^{(n)}$ and removing loops. Similarly, for each $i$, collapse all of the vertices of $U_{i}^{(n)}$ to a single vertex $z_{i}^{(n)}$ and remove all the loops. The new graph $\widetilde{G}_{n}=(\widetilde{V}_{n}, \widetilde{E}_{n})$ is a finite planar graph. Let $\mathcal{R}_{n}$ be the $p$-harmonic tiling associated to $\widetilde{G}_{n}$ with source vertex $o$ and sink vertex $z_{\ast}^{(n)}$. This comes from the function $h_{n}:V_{n}\rightarrow{\mathbb{R}}$ which is $p$-harmonic on $\widetilde{V}_{n}\setminus{\{o,z_{\ast}^{(n)}\}}$ and satisfies $h_{n}(o)=0$, $h_{n}(z_{\ast}^{(n)})=1$, and its $q$-harmonic conjugate $\widetilde{h}_{n}:\widetilde{V}_{n}\rightarrow{(\mathbb{R}/\eta_{n}\mathbb{Z})}$, where $\eta_{n}=\mathcal{E}_{p}(h_{n})$. If we could show that $h_{n}\rightarrow{h}$ both pointwise and in $\mathcal{D}_{p}(G)$ to $h$ on $G$, then parts (1) and (2) of Theorem \ref{thm: infinite tiling theorem}, would follow immediately from the finite case, Theorem \ref{thm: finite tiling theorem}.  

    Let $g_{n}=1-h_{n}$. The key point is that if we think of $g_{n}$ as a function on $V$ by separating the vertices that we previously contracted, $g_n\in\mathcal{D}_{p,0}(G)$, even though it may have
    infinite support. Indeed, $g_n=0$ on $U_{*}$, and unique $p$-absorption
    ensures that every other component $U_{i}^{(n)}$ of $G\setminus{V_{n}}$ is $p$-parabolic. Let $S_{i}^{(n)}$ be the finite set of vertices of $U_{i}^{(n)}$ adjacent to $V_{n}$. There exist finitely supported functions
$(\chi^{(n)}_{i,k})_{k\geq{1}}$ on $U_{i}^{(n)}$ equal to $1$ on $S_{i}^{(n)}$ with
$\mathcal{E}_{p}(\chi_{i,k}^{(n)};U_{i}^{(n)})\rightarrow{0}$ as $k\rightarrow{0}$, where this energy only counts edges between vertices of $U_{i}^{(n)}$. For each $k\in{\mathbb{N}}$, let $f_{k}$ be the function on $V$ that agrees with $g_{n}$ on $V_{n}\cup{U_{\ast}^{(n)}}$. Meanwhile, on each set $U_{i}^{(n)}$, the value of $f_{k}$ is $g_{n}(z_{i}^{(n)})\cdot\chi_{i,k}^{(n)}$. Recall that $g_{n}(z_{i}^{(n)})$ is the value of $g_{n}$ on $U_{i}^{(n)}$. The resulting
function has finite support and agrees with $g_{n}$ at both ends of every edge leaving $V_{n}$. Thus, $f_{k}(o)=1$, and
\begin{equation*}
    \mathcal{E}_{p}(f_{k}-g_{n})=\sum_{i=1}^{m_{n}}|g_{n}(z_{i}^{(n)})|^{p}\mathcal{E}_{p}(\chi_{i,k}^{(n)};U_{i}^{(n)})\rightarrow{0}, \quad\text{ as }k\rightarrow{\infty}.
\end{equation*}
Thus, $g_{n}\in{\mathcal{D}_{p,0}(G)}$ for all $n\in{\mathbb{N}}$, and so $\eta\leq{\mathcal{E}_{p}(g_{n})}=\eta_{n}$ for all $n\in{\mathbb{N}}$. 

Conversely, let $f$ have finite support and satisfy $f(o)=1$. Whenever $V_{n}$ contains its support, $1-f$ restricts to a competitor for
$h_{n}$ on $\widetilde{G}_{n}$ with the same $p$-energy. Hence, $\limsup_{n\to\infty}\eta_n\leq\mathcal{E}_{p}(f)$. Taking the infimum over $f$ gives
$\eta_n\to\eta$ as $n\rightarrow{\infty}$. Having proven that the energies of the functions $g_{n}$ converge to $\eta$, the same argument as in the proof of Lemma \ref{lem: p-potential for infinite graphs} tells us that $g_{n}\rightarrow{g}=1-h$ both pointwise and in $\mathcal{D}_{p}(G)$. Hence, $h_{n}\rightarrow{h}$ both pointwise and in $\mathcal{D}_{p}(G)$ which by our discussion from earlier implies (1) and (2). 
    
    Fix $x\in C\setminus\widetilde{h}(V^*)$. Starting at $o$, follow strictly rising edges $E$
    whose arcs  $I_{e}$ contain $x$. By (2) there is always a next edge, and two distinct choices would
    overlap immediately above the vertex, contrary to (1). For the resulting ray
    $\gamma_x=(v_0,v_1,\ldots)$ set
    \[
    T(x)=\lim_{k\to\infty}h(v_k),\qquad
    i(e)=\text{length}\{x:e\in\gamma_x\},\quad\text{when }dh(e)\ge0 .
    \]
    Extend $i$ antisymmetrically. Measurability follows from finite initial paths.
    Since the excluded set is countable and each ray is simple, $\text{div}(i)=\eta\mathbf 1_{\{o\}}$ with outward divergence.
    Also $|i(e)|\le |I_e|=|dh(e)|^{p-1}$, so $\sum_e |i(e)|^q\le\Ep(h)=\eta$.
    Counting each edge once in the rising orientation, we obtain
    \[
        \int_C T(x)\,dx=\sum_e i(e)\,dh(e)=-\sum_e i(e)\,dg(e)=\eta g(o)=\eta .
    \]
    The first equality sums the rises along the rays by Tonelli's theorem.
    Summation by parts gives $-\sum_e i(e)\,df(e)=\eta f(o)$ for finitely supported $f$,
    and hence for $g\in\Dzero$ by H\"older's inequality. Since $T\le1$ and $|C|=\eta$,
    we have $T=1$ almost everywhere. For each such $x$ and $0\le t<1$, stop at the first height
    above $t$. The tiles up to this step cover $\{x\}\times[0,t]$, proving (3).
\begin{figure}[htbp]
\centering
\input{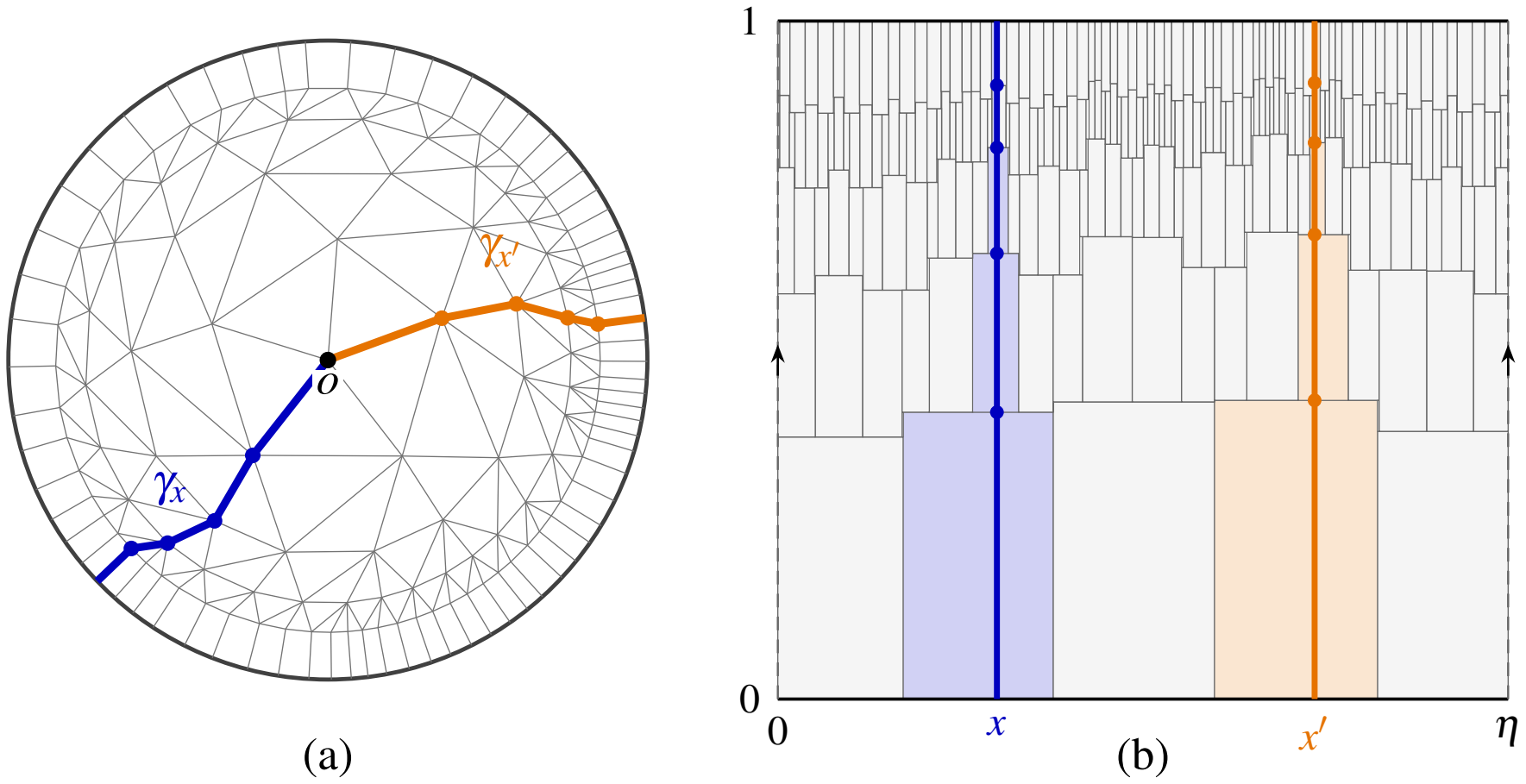}
\caption{Part (3) of Theorem~\ref{thm: infinite tiling theorem}, illustrated for $p=3$ with the finite portion of the graph of Figure~\ref{fig:square-tiling} (outer boundary wired, as in the approximation by finite graphs; the horizontal scale is enlarged). (a)~The rays $\gamma_x$ and $\gamma_{x'}$ obtained by starting at $o$ and repeatedly following the rising edge whose arc $I_e$ contains $x$, respectively $x'$. (b)~The corresponding vertical segments: $\gamma_x$ visits exactly the tiles met by $\{x\}\times[0,1)$, and its vertices are the horizontal segments crossed (dots), at heights $h(v_k)\uparrow T(x)$. Since $T(x)=1$ for almost every $x$, each segment $\{x\}\times[0,t]$ with $t<1$ meets only finitely many tiles. The same rays are used in Section~\ref{sec: boundary traces and finite energy extensions}: integrating over $x$ a sum over the edges of $\gamma_x$ weights each edge $e$ by the length of $I_e$.}
\label{fig:rays}
\end{figure}
\end{proof}

\section{Boundary Traces and Finite Energy Extensions}
\label{sec: boundary traces and finite energy extensions}
Having defined these $p$-harmonic tilings, the proof of Theorem \ref{thm:existence} follows by an analogous argument to the one used by Benjamini and Schramm to prove the same result for $2$-harmonic functions on graphs in \cite{BS-square}. 

We saw that in Section \ref{sec: p-harmonic tilings for infinite graphs}, for infinite, connected, planar graphs, we have a $p$-harmonic tiling only when our graph is uniquely $p$-absorbing. Thus, our first step is to reduce the proof of Theorem \ref{thm:existence} to the uniquely $p$-absorbing case.

\begin{lem}
    Fix $p>1$. Suppose $G=(V,E)$ is a connected, locally finite, $p$-nonparabolic graph that is not uniquely $p$-absorbing. Then $G$ admits nonconstant, bounded $p$-harmonic functions with finite $p$-energy.  
\end{lem}
Notice that while Theorem \ref{thm:existence} required that $p\geq{2}$, the above result actually holds for all $p>1$. In addition, it doesn't require planarity or uniformly bounded degrees.  
\begin{proof}
Choose a finite set $A\subseteq{V}$ such that $G\setminus{A}$ has two distinct $p$-nonparabolic connected components $C_{1}, C_{2}$. Let $f=\mathbf{1}_{C_{1}}$ and let $(V_{n})_{n\geq{1}}$ be an exhaustion of $V$ by finite sets. That is, $V_{1}\subseteq{V_{2}}\subseteq{V_{3}}\subseteq{...}$, and $\bigcup_{n\geq{1}}V_{n}=V$. For each $n$, let $h_{n}$ be the function of minimal $p$-energy among all functions agreeing with $f$ outside $V_{n}$. Since $p$-harmonic functions minimize $p$-energy, $h_{n}$ is $p$-harmonic on $V_{n}$, and
\[
0\le h_n\le1,\qquad
\mathcal E_p(h_n)\le\mathcal E_p(f)<\infty.
\]
Passing to a subsequence, we may assume that $h_n\rightarrow{h}$ both pointwise and in $\mathcal{D}_{p}(G)$. By local finiteness and Fatou's lemma, $h$ is bounded, $p$-harmonic and has finite $p$-energy.

It remains to show that \(h\) is nonconstant. To see this, fix points $x_{i}\in{C_{i}}$ for $i=1,2$. The functions $1-h_{n}$ on $C_{1}$ and $h_{n}$ on $C_{2}$ are finitely supported. Hence, by the variational formula for $p$-capacity, 
\begin{equation*}
    \mathcal{E}_{p}(h_{n})\geq{\capop_{p,C_{1}}(x_{1})|1-h_{n}(x_{1})|^{p}+\capop_{p,C_{2}}(x_{2})|h_{n}(x_{2})|^{p}}
\end{equation*}
If $h\equiv{c}$, taking the limit as $n\rightarrow{\infty}$ yields: 
\begin{equation*}
    0\geq{\capop_{p,C_{1}}(x_{1})(1-c)^{p}+\capop_{p,C_{2}}(x_{2})c^{p}}.
\end{equation*}
However, the right hand side is strictly greater than $0$ for any $c\in{[0,1]}$, since $C_{1}$ and $C_{2}$ are both $p$-nonparabolic. A contradiction. Hence, $h$ is a nonconstant, bounded, $p$-harmonic function on $G$ with finite $p$-energy.
\end{proof}
Now we just need to address the uniquely $p$-absorbing case. This is the most involved part of the proof. 

Hereafter, we assume that all of our graphs are connected, planar, and uniquely $p$-absorbing, with vertex degrees at most $\Delta$. Throughout, we will frequently use the shorthand $C=\mathbb{R}/\eta\mathbb{Z}$, where $\eta=\capop_{p}(G)$ for whatever $p$-uniquely absorbing, connected, planar graph we are considering. Let $C'$ denote the set of $x\in{C}$ such that the segment $\{x\}\times{[0,t]}$ is contained in finitely many rectangles of our tiling for all $t\in{[0,1)}$. By part (4) of Theorem \ref{thm: infinite tiling theorem}, $C'$ has full measure in $C$. Given $t\in{[0,1)}$ and $x\in{C'}$, there is a unique edge $e\in{E}$ such that $(x,t)$ is contained in the rectangle $R_{e}$, but not on its bottom edge. If $R_{e}=[\widetilde{h}(u),\widetilde{h}(v)]\times{[h(x),h(y)]}$, let $\nu(x,t)$ denote the vertex $x\in{V}$. For every $v\in{V}$, let $x_{v}$ be an arbitrary point in $I_{v}$. 
\begin{lem}
\label{lem: uniform bound on p-energy}
    Suppose $\phi:C\rightarrow{\mathbb{R}}$ be Lipschitz. For any $v\in{V}$, let $\widehat{\phi}(v)=\phi(x_{v})$, where $x_{v}$ is an arbitrary point in $I_{v}$. Then:
    \begin{equation}
        \mathcal{E}_{p}(\widehat{\phi})\lesssim_{p,\Delta}{\|\phi\|^{p}_{Lip(C)}}\eta
    \end{equation}
    provided that $p\geq{2}$. 
\end{lem}
    \begin{proof}
        Let $e=\{u,v\}$ be an edge of $G$. Recall that $I_{u}$ and $I_{v}$ both contain $I_{e}$. Hence, $I_{u}\cap{I_{v}}\neq{\emptyset}$ and we have: 
        \begin{align*}
            |\widehat{\phi}(v)-\widehat{\phi}(u)|^{p}&=|\phi(x_{v})-\phi(x_{u})|^{p}\leq{\|\phi\|_{Lip(C)}^{p}|x_{v}-x_{u}|^{p}}\leq{\|\phi\|_{Lip(C)}^{p}\left(\text{length}(I_{v})+\text{length}(I_{u})\right)^{p}} \\ 
            &\leq{(2\Delta)^{p}\|\phi\|^{p}_{Lip(C)}}\left[\sum_{y:y\sim{u}}\text{length}(I_{(u,y)})^{p}+\sum_{y:y\sim{v}}\text{length}(I_{(v,y)})^{p}\right] \\
            &={(2\Delta)^{p}\|\phi\|^{p}_{Lip(C)}}\left[\sum_{y:y\sim{u}}|h(y)-h(u)|^{p(p-1)}+\sum_{y:y\sim{v}}|h(y)-h(v)|^{p(p-1)}\right] \\ 
            &\leq{{(2\Delta)^{p}\|\phi\|^{p}_{Lip(C)}}\left[\sum_{y:y\sim{u}}|h(y)-h(u)|^{p}+\sum_{y:y\sim{v}}|h(y)-h(v)|^{p}\right]},
        \end{align*}
        where the last inequality uses the fact that $p\geq{2}$. Summing this last quantity over the edges of $G$, each edge is counted at most $(\Delta-1)^{2}$ times. Hence
        \begin{align*}
            \mathcal{E}_{p}(\widehat{\phi})\leq{(2\Delta)^{p}(\Delta-1)^{2}\|\phi\|^{p}_{Lip(C)}\mathcal{E}_{p}(h)}=(2\Delta)^{p}(\Delta-1)^{2}\|\phi\|^{p}_{Lip(C)}\eta.
        \end{align*}
    \end{proof}
\begin{lem}
\label{lem: existence of nontrivial p-harmonic functions, plus L^1 convergence near the boundary}
    Let $\phi:C\rightarrow{\mathbb{R}}$ be a Lipschitz function on $C$. Then for any $p\geq{2}$ there is a bounded $p$-harmonic function $f:V\rightarrow{\mathbb{R}}$ with finite $p$-energy such that $\lim\limits_{t\rightarrow{1^{+}}}f(\nu(x,t))=\phi(x)$ in $L^{1}(C)$.
\end{lem}
\begin{proof}
    Define $\widehat{\phi}(v)=\phi(x_{v})$ as in the proof of Lemma \ref{lem: uniform bound on p-energy}. From this lemma, we know that $\widehat{\phi}$ has finite $p$-energy. For any $s\in{(0,1)}$, let $V_{s}$ be the set of vertices $v\in{V}$ such that $h(v)<s$. It is easy to see that among all functions $g:V\rightarrow{\mathbb{R}}$ that agree with $\widehat{\phi}$ on $V\setminus{V_{s}}$, there is one of minimal $p$-energy. Let $g_{s}:V\rightarrow{\mathbb{R}}$ be this function of minimal $p$-energy. From the fact that $g_{s}$ is a minimizer, it readily follows that $g_{s}$ is $p$-harmonic on $V_{s}$, $\mathcal{E}_{p}(g)\leq{\mathcal{E}_{p}(\widehat{\phi})}$, and $\sup_{v\in{V}}|g_{s}(v)|\leq{\sup_{v\in{V}}\widehat{|\phi}(v)|}\leq{\sup_{x\in{C}}|\widehat{\phi}(x)|}$. 

    Fix $t\in{(0,1)}$. For every $x\in{C'}$, let $\gamma_{x}$ be the set of directed edges $\vec{e}\in{\vec{E}}$ such that $t<h(e^{-})\leq{h(e^{+})}$ and $x\in{I_{e}}$. Then $\gamma_{x}$ forms an infinite directed path starting at $\nu(x,t)$ that contains all vertices $\nu(x,\tau)$ for $\tau\in{[t,1)}$. Since for every $\delta>0$ there are at most finitely many rectangles in our tiling with height at least $\delta$, it follows from the continuity of $\phi$ that $\lim_{\tau\rightarrow{1^{-}}}g_{s}(\nu(x,\tau))=\lim_{\tau\rightarrow{1^{-}}}\widehat{\phi}(\nu(x,\tau))=\phi(x)$. This sets the stage for the following estimate: 
    \begin{align}
    \label{eqn: estimate for L^1 distance}
        \begin{split}
        \int_{C'}|\phi(x)-g_{s}(\nu(x,t))|dx&= \int_{C'}|\lim_{\tau\rightarrow{1^{-}}}g_{s}(\nu(x,\tau))-g_{s}(\nu(x,t))|dx \\ 
        &\leq{\int_{C'}\sum_{\vec{e}\in{\gamma_{x}}}|\nabla{g_{s}}(\vec{e})|dx} \\
        &=\frac{1}{2}\sum_{\vec{e}\in{\vec{E}}}\text{length}(I_{e})|\nabla{g_{s}}(\vec{e})|\cdot\textbf{1}_{\{h(e^{-}), h(e^{+})>t\}} \\ 
        &=\frac{1}{2}\sum_{\vec{e}\in{\vec{E}}}c(e)|\nabla{h}(\vec{e})|^{p-1}\cdot|\nabla{g_{s}}(\vec{e})|\cdot\textbf{1}_{\{h(e^{-}), h(e^{+})>t\}} \\
        &\lesssim{\Big(\sum_{\vec{e}\in\vec{E}}|\nabla{h}(\vec{e})|^{p}\textbf{1}_{\{h(e^{-}), h(e^{+})>t\}}\Big)^{1/q}\mathcal{E}_{p}(g_{s})^{1/p}} \\
        &\lesssim{\text{Area}(C\times{[t,1]})^{1/q}\mathcal{E}_{p}(\widehat{\phi})}={(\eta(1-t))^{1/q}\mathcal{E}_{p}(\widehat{\phi})}
        \end{split}
    \end{align}
    Recall that the functions $g_{s}$ are uniformly bounded. Hence, we can find a sequence $(s_{n})_{n\geq{1}}$ in $(0,1)$ tending to $1$ so that the limit, $\lim_{n\rightarrow{\infty}}g_{s_{n}}(v)$, exists for all $v\in{V}$. Define: 
    \begin{equation}
        f(v)=\lim_{n\rightarrow{\infty}}g_{s_{n}}(v)
    \end{equation}
    Then $f$ is a $p$-harmonic function on $G$ that satisfies $\mathcal{E}_{p}(f)\lesssim{\mathcal{E}_{p}(\widehat{\phi})}$. Furthermore, because the functions $g_{s}$ are uniformly bounded and $\lim_{n\rightarrow{\infty}}g_{s}(v)=f(v)$, we have that: 
    \begin{equation}
        \lim_{n\rightarrow{\infty}}\int_{C'}|f(\nu(x,t))-g_{s_{n}}(\nu(x,t))|dx=0
    \end{equation}
    Combined with our estimate in \ref{eqn: estimate for L^1 distance}, this gives us: 
    \begin{equation*}
        \int_{C}|f(\nu(x,t))-\phi(x)|dx\lesssim{(\eta(1-t))^{1/q}\mathcal{E}_{p}(\widehat{\phi})^{1/p}}
    \end{equation*}
    from which the desired result immediately follows. 
\end{proof}
\begin{lem}
\label{lem: L^1 convergence for arbitrary D_p functions}
    Suppose $f:V\rightarrow{\mathbb{R}}$ is a function of finite $p$-energy (not necessarily $p$-harmonic!). Then the limit $\lim_{t\rightarrow{1^{-}}}f(\nu(x,t))$ exists in $L^{1}(C)$. Furthermore, the linear operator $T:\mathcal{D}_{p}(G)\rightarrow{L^{1}(C)}$ given by: 
    $$
    T(f):=\lim_{t\uparrow{1}}f(\nu(\cdot,t)),
    $$
    is continuous.   
\end{lem}
\begin{proof}
    By the exact same argument as in the proof of \ref{lem: existence of nontrivial p-harmonic functions, plus L^1 convergence near the boundary}, if $0<t\leq{t'}<1$ we have that: 
    \begin{equation*}
        \int_{C'}|f(\nu(x,t))-f(\nu(x,t'))|dx\lesssim{(\eta(t'-t))^{1/q}\mathcal{E}_{p}(f)^{1/p}}
    \end{equation*}
    From this, the desired result follows immediately. 
\end{proof}
\begin{cor}
\label{cor: L-1 boundary limit is 0 for functions in D-p,0}
    If $f\in{\mathcal{D}_{p,0}(G)}$, then $f(\nu(x,t))\rightarrow{0}$ in $L^{1}(C)$ as $t\rightarrow{1^{-}}$.
\end{cor}
\begin{remark}
    Let $\mathcal{HD}_{p}(G)$ be the set of $p$-harmonic functions in $\mathcal{D}_{p}(G)$. The Royden decomposition for $\mathcal{D}_{p}(G)$ tells us that any function in $f\in\mathcal{D}_{p}(G)$ has a unique decomposition as: 
\begin{equation*}
    f=h+g,
\end{equation*}
where $h\in\mathcal{HD}_{p}(G)$ and $g\in\mathcal{D}_{p,0}(G)$. By Corollary \ref{cor: L-1 boundary limit is 0 for functions in D-p,0},
\begin{equation*}
    \lim_{t\uparrow{1}}f(\nu(x,t))=\lim_{t\uparrow{1}}h(\nu(x,t)) \quad\text{in $L^{1}(C)$.}
\end{equation*}
In other words, the $p$-harmonic part of $f$ in the Royden decomposition uniquely determines its boundary behavior in the cylinder. If we could prove that a function $h\in{\mathcal{HD}_{p}(G)}$ whose boundary limit in the cylinder is identically $0$ in $L^{1}(C)$ must be identically $0$, it would follow that for any $p$-harmonic function $h\in{\mathcal{HD}_{p}(G)}$, its trace on the boundary of the cylinder, $T(h)\in{L^{1}(C)}$, uniquely determines the values of $h$ on $G$. Equivalently, the kernel of $T$ is precisely $\mathcal{D}_{p,0}(G)$.    
\end{remark}

\section{Uniform Convergence for Continuous Boundary Data}
\label{sec: uniform convergence for continuous boundary data}

In this section, we will prove several results which make the informal statement in Theorem \ref{thm:boundary-intro} precise. The idea is that for sufficiently regular boundary data, we have quantitative estimates for how close our $p$-harmonic function is to its boundary data, near the boundary of the tiling.

The key idea is a trick we learned from a paper of Gwynne and Bou-Rabee \cite{BG25}: if the $p$-energy of a function is small, then by Markov's inequality, the oscillation of our function is small on a dense set of lines. From there, the maximum and comparison principle for $p$-harmonic functions allow us to upgrade our estimate for the oscillation along these lines to a global estimate.   

\begin{thm}
\label{thm: rate of convergence at the boundary for Lipschitz functions on tilings}
    Suppose $G=(V,E)$ is a connected, planar, uniquely $p$-absorbing graph with vertex degrees at most $\Delta$. Let $C\times{[0,1)}$ be the cylinder tiled by some $p$-harmonic tiling of $G$. Let $\phi:C\rightarrow{\mathbb{R}}$ be a Lipschitz function on $C$. Then for any $p\geq{2}$, there exists a bounded $p$-harmonic function $f:V\rightarrow{\mathbb{R}}$ with finite $p$-energy such that the functions $(f(\nu(x,t)))_{0\leq{t}<1}$ converge uniformly to $\phi$ as $t\uparrow{1}$: 
    $$
    \lim_{t\uparrow{1}}\|f(\nu(\cdot,t))-\phi(x)\|_{L^{\infty}(C)}=0.
    $$
    In fact 
    \begin{equation*}
        |f(\nu(x,s))-\phi(x)|\lesssim_{p,\Delta}{\big(\|\phi\|_{L^{\infty}(C)}+\|\phi\|_{Lip(C)}(1+\eta)\big)(1-s)^{\frac{1}{2q+1}}},
    \end{equation*}
    for all $(x,s)\in{C\times{(0,1)}}$.
\end{thm}
\begin{proof}
    Recall that for the extension $\widehat{\phi}:V\rightarrow{\mathbb{R}}$ of $\phi$ to $G$ given by $\widehat{\phi}(\nu(x,t))=\phi(x)$, we can find a sequence $t_{n}\uparrow{1}$ so that if $f_{n}$ is the $p$-harmonic extension of $\widehat{\phi}|_{V\setminus{V_{t_{n}}}}$ to $V$, then the sequence of functions $(f_{n})_{n\geq{1}}$ converges to some limiting function $f$, pointwise. Furthermore, $f\in{\mathcal{D}_{p}(G)}$.
    
    Fix $0<s<1$ and suppose $t_{n}>s$. Let $0<t<s$ be a real number. $t$ is an intermediate scale whose exact value will be determined later in the proof. Our starting point is the estimate: 
    \begin{equation*}
        \int_{C}\sum_{\vec{e}\in{\gamma_{x,t,t_{n}'}}}|\nabla{f_{n}}(\vec{e})|dx\leq{(\eta(t_{n}-t))^{1/q}\mathcal{E}_{p}(\widehat{\phi})^{1/p}}\lesssim_{p,\Delta}{\eta\|\phi\|_{Lip(C)}(t_{n}-t)^{1/q}},
    \end{equation*}
    which we saw earlier in Equation \ref{eqn: estimate for L^1 distance}. By Markov's inequality, 
    \begin{equation*}
        m\Big(\{x\in{C}:\sum_{\vec{e}\in{\gamma_{x,t,t_{n}'}}}|\nabla{f_{n}}(\vec{e})|>\lambda\}\Big)\lesssim_{p,\Delta}{\lambda^{-1}\eta\|\phi\|_{Lip(C)}(t_{n}-t)^{1/q}}
    \end{equation*}
    Hence we can find a sequence of points $x_{1}, x_{2}, x_{3}, ..., x_{m}\in{C}$, which we write in counterclockwise order, so that $x_{i}$ and $x_{i+1}$ are at most $\lambda^{-1}\eta\|\phi\|_{Lip(C)}(t_{n}-t)^{1/q}$ apart for all $i$ (where our indices $i$ are viewed modulo $m$), and: 
    \begin{equation*}
        \sum_{\vec{e}\in{\gamma_{x_{i},t,t_{n}'}}}|\nabla{f_{n}}(\vec{e})|\leq{\lambda} \quad\text{for all $i$.}
    \end{equation*}
    As an immediate consequence of this, we have that: 
    \begin{equation*}
        \osc_{v\in{\gamma_{x_{i},t,t_{n}}}}f_{n}(v)\leq{\lambda} \quad \text{for all $i$.}    
    \end{equation*}
    In other words, $(\gamma_{x_{i}, t_{n},t})_{i=1}^{m}$ is a finite set of lines in our cylinder along which the value of $f_{n}$ doesn't change very much. See Figure~\ref{fig:lipschitz-lines}.
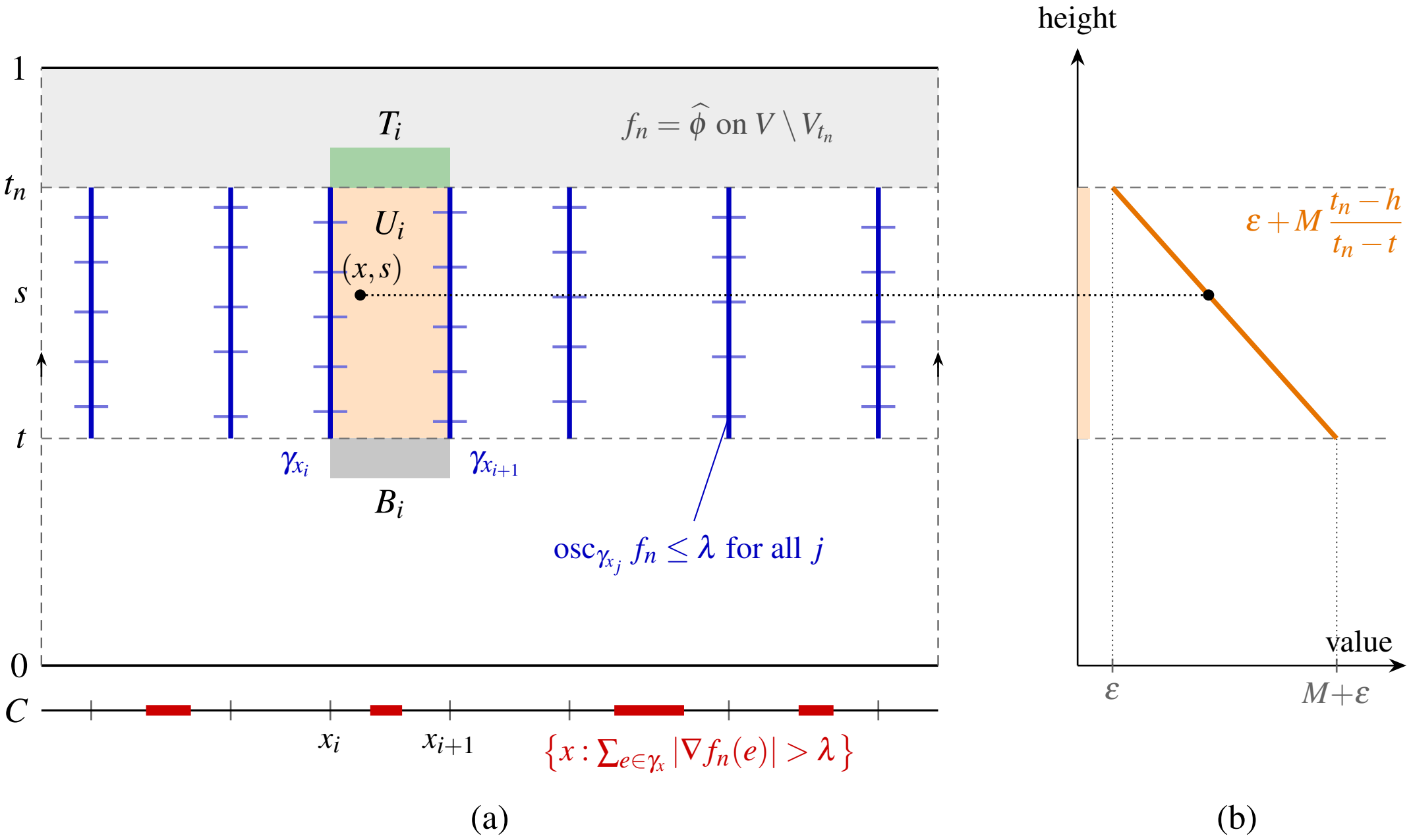
\begin{figure}[htbp]
\centering
\begin{tikzpicture}[>={Stealth[length=5pt,width=4pt]}]
\def\W{9}\def\H{6}
\def\yt{2.28}\def\ytn{4.8}\def\ys{3.72}
\fill[black!7] (0,\ytn) rectangle (\W,\H);
\node[font=\footnotesize, black!70, align=center] at (6.9,5.45) {$f_n=\widehat\phi$ on $V\setminus V_{t_n}$};
\fill[figEfill!80] (2.9,\yt) rectangle (4.1,\ytn);
\fill[green!50!black!35] (2.9,\ytn) rectangle (4.1,5.2);
\fill[black!22] (2.9,1.88) rectangle (4.1,\yt);
\node[font=\small] at (3.5,4.42) {$U_i$};
\node[font=\small] at (3.5,5.42) {$T_i$};
\node[font=\small] at (3.5,1.62) {$B_i$};
\draw[black!55, densely dashed] (0,\yt) -- (\W,\yt);
\draw[black!55, densely dashed] (0,\ytn) -- (\W,\ytn);
\node[font=\small, left] at (0,\yt) {$t$};
\node[font=\small, left] at (0,\ytn) {$t_n$};
\node[font=\small, left] at (0,\ys) {$s$};
\node[font=\small, left] at (0,0) {$0$};
\node[font=\small, left] at (0,\H) {$1$};
\draw[pframe] (0,0) -- (\W,0) (0,\H) -- (\W,\H);
\draw[cylside] (0,0) -- (0,\H) (\W,0) -- (\W,\H);
\draw[-{Stealth[length=4pt]}, line width=0.5pt] (0,2.9) -- (0,3.15);
\draw[-{Stealth[length=4pt]}, line width=0.5pt] (\W,2.9) -- (\W,3.15);
\foreach \x/\a/\b/\c/\d/\e in {0.5/2.6/3.05/3.55/4.05/4.5, 1.9/2.5/3.15/3.6/4.2/4.6, 2.9/2.55/3.0/3.5/3.95/4.45, 4.1/2.45/2.95/3.4/4.0/4.55, 5.3/2.65/3.2/3.7/4.15/4.6, 6.9/2.5/3.1/3.65/4.1/4.5, 8.4/2.6/3.0/3.45/3.95/4.4}{
  \foreach \y in {\a,\b,\c,\d,\e}{\draw[figPath!55, line width=0.8pt] (\x-0.17,\y) -- (\x+0.17,\y);}
  \draw[figPath, line width=1.4pt] (\x,\yt) -- (\x,\ytn);
  \draw[black!60, line width=0.5pt] (\x,-0.55) -- (\x,-0.35);
}
\node[font=\footnotesize, figPath, anchor=east] at (2.85,2.02) {$\gamma_{x_i}$};
\node[font=\footnotesize, figPath, anchor=west] at (4.15,2.02) {$\gamma_{x_{i+1}}$};
\draw[figPath, line width=0.4pt] (6.9,2.5) -- (6.55,1.45);
\node[font=\footnotesize, figPath, anchor=north] at (6.5,1.45) {$\operatorname{osc}_{\gamma_{x_j}}f_n\le\lambda$ for all $j$};
\fill (3.2,\ys) circle (1.6pt);
\node[font=\footnotesize, above=-1pt] at (3.32,\ys) {$(x,s)$};
\draw[line width=0.6pt] (0,-0.45) -- (\W,-0.45);
\foreach \u/\v in {1.05/1.5, 3.3/3.62, 5.75/6.45, 7.6/7.95}{\draw[red!80!black, line width=3pt] (\u,-0.45) -- (\v,-0.45);}
\node[font=\footnotesize, below] at (2.9,-0.55) {$x_i$};
\node[font=\footnotesize, below] at (4.1,-0.55) {$x_{i+1}$};
\node[font=\footnotesize, red!80!black, below, align=center] at (6.6,-0.55) {$\big\{x:\sum_{e\in\gamma_x}|\nabla f_n(e)|>\lambda\big\}$};
\node[font=\small, left] at (0,-0.45) {$C$};
\node[font=\small] at (4.5,-1.55) {(a)};
\begin{scope}[shift={(10.4,0)}]
  \draw[->, line width=0.5pt] (0,0) -- (0,\H+0.2) node[above, font=\footnotesize] {height};
  \draw[->, line width=0.5pt] (0,0) -- (3.3,0) node[above left, font=\footnotesize] {value};
  \draw[black!55, densely dashed] (0,\yt) -- (3.1,\yt);
  \draw[black!55, densely dashed] (0,\ytn) -- (3.1,\ytn);
  \fill[figEfill!80] (0,\yt) rectangle (0.12,\ytn);
  \draw[line width=1.4pt, figE] (2.6,\yt) -- (0.35,\ytn);
  \draw[black!60, line width=0.5pt] (0.35,-0.07) -- (0.35,0.07) node[below=3pt, font=\footnotesize] {$\varepsilon$};
  \draw[black!60, line width=0.5pt] (2.6,-0.07) -- (2.6,0.07) node[below=3pt, font=\footnotesize] {$M{+}\varepsilon$};
  \draw[densely dotted, black!70] (0.35,0) -- (0.35,\ytn) (2.6,0) -- (2.6,\yt);
  \pgfmathsetmacro{\xs}{0.35 + 2.25*(4.8-3.72)/(4.8-2.28)}
  \draw[densely dotted, line width=0.6pt] (-10.4+3.2,\ys) -- (\xs,\ys);
  \fill (\xs,\ys) circle (1.6pt);
  \node[font=\footnotesize, figE, align=left, anchor=west] at (1.55,4.45) {$\varepsilon+M\,\dfrac{t_n-h}{t_n-t}$};
  \node[font=\small] at (1.6,-1.55) {(b)};
\end{scope}
\end{tikzpicture}
\caption{The proof of Theorem~\ref{thm: rate of convergence at the boundary for Lipschitz functions on tilings}. (a)~By Markov's inequality, the set of $x\in C$ with $\sum_{e\in\gamma_{x}}|\nabla f_n(e)|>\lambda$ (red) is small, so there are points $x_1,\dots,x_m$ outside it with small gaps. Along each path $\gamma_{x_j}=\gamma_{x_j,t,t_n}$ (blue; the short ticks indicate the horizontal segments of its vertices), $f_n$ oscillates by at most $\lambda$. The vertices $U_i$ whose segments lie in $[x_i,x_{i+1}]\times[t,t_n)$ are bounded by $\gamma_{x_i}$, $\gamma_{x_{i+1}}$, $T_i$, where $f_n=\widehat{\phi}$, and $B_i$. (b)~The comparison function $\varepsilon+M\frac{t_n-h}{t_n-t}$, an affine function of the $p$-harmonic function $h$, where $M$ bounds $|f_n-\phi(x_i^{\ast})|$ on $B_i$ (same vertical scale as in (a)). It dominates $\pm(f_n-\phi(x_i^{\ast}))$ on $\partial U_i$, hence on $U_i$ by the comparison principle, and its value at height $s$ bounds $|f_n(\nu(x,s))-\phi(x_i^{\ast})|$.}
\label{fig:lipschitz-lines}
\end{figure}
For any $a,b\in{C}$ and $c,d\in{[0,1]}$, let $V_{a,b,c,d}$ be the set of vertices that are the endpoint of an edge $e\in{E}$ such that $R_{e}\subseteq{[a,b]\times{[c,d)}}$. Equivalently, recalling that vertices of our graph correspond to connected components of horizontal lines in our tiling, $V_{a,b,c,d}$ is the set of vertices whose corresponding horizontal line in the tiling is contained in $[a,b]\times{[c,d)}$. We now focus our attention on the rectangle $[x_{i},x_{i+1}]\times{[t,t_{n})}$ in our tiling, which corresponds to the set of vertices $U_{i}:=V_{x_{i},x_{i+1},t,t_{n}}$. Associating these vertices with their embedding in the cylinder, $U_{i}$ is bounded on the left by $\gamma_{x_{i}, t_{n},t}$, on the right by $\gamma_{x_{i+1}, t_{n},t}$, and on the top and bottom by $T_{i}$ and $B_{i}$. $T_{i}$ is the set of vertices whose $y$-coordinate in the tiling is at least $t_{n}$ that have a neighbor in $U_{i}$. Similarly, $B_{i}$ is the set of vertices in our tiling whose $y$-coordinate is less than $t$ that have a neighbor in $U_{i}$. Because $f_{n}|_{T_{i}}=\widehat{\phi}$,
    \begin{equation*}
        \osc_{v\in{T_{i}}}f_{n}(v)\leq{\|\phi\|_{Lip(C)}|x_{i+1}-x_{i}|}\leq{\|\phi\|_{Lip(C)}\lambda}.
    \end{equation*}
    Let $\partial{U_{i}}$ be the set of vertices in $V\setminus{U_{i}}$ that have a neighbor in $U_{i}$. Because $T_{i}$ intersects both $\gamma_{x_{i},t,t_{n}}$ and $\gamma_{x_{i+1},t,t_{n}}$, we have that: 
    \begin{equation*}
        \osc_{v\in{\partial{U_{i}}\setminus{B_{i}}}}f_{n}(v)\lesssim_{\Delta,p}{\lambda\|\phi\|_{Lip(C)}+\lambda^{-1}\eta\|\phi\|_{Lip(C)}(t_{n}-t)^{1/q}}.
    \end{equation*}
    Optimizing in $\lambda$, we have that:
     \begin{equation}
     \label{eqn: oscillation estimate on the boundary of U-i minus T-i}
        \osc_{v\in{\partial{U_{i}}\setminus{B_{i}}}}f_{n}(v)\lesssim_{\Delta,p}{(1+\eta)\|\phi\|_{Lip(C)}(t_{n}-t)^{1/2q}}.
    \end{equation}
    Let $x_{i}^{\ast}:=\frac{x_{i}+x_{i+1}}{2}$. Equation \ref{eqn: oscillation estimate on the boundary of U-i minus T-i} tells us that the value of $f_{n}$ on $\partial{U}_{i}\setminus{B_{i}}$ is close to $f_{n}(\nu(x_{i}^{\ast},t_{n}))=\phi(x_{i}^{\ast})$. On $B_{i}$, the most we can say is that $|f_{n}|\leq{\|\phi\|_{L^{\infty}(C)}}$. Define 
    $$
    \varepsilon:=C(1+\eta)\|\phi\|_{Lip(C)}(t_{n}-t)^{1/2q},
    $$ 
    where $C=C(p,\Delta)>0$ is a constant so that $ \osc_{v\in{\partial{U_{i}}\setminus{B_{i}}}}f_{n}(v)\leq{\varepsilon}$. Then: 
    \begin{equation*}
        \frac{\|\phi\|_{L^{\infty}(C)}(t_{n}-h(\cdot))}{t_{n}-t}\geq{f_{n}(\cdot)-\phi(x_{i}^{\ast})-\varepsilon} \quad\text{on $\partial{U_{i}}$,}
    \end{equation*}
    and: 
    \begin{equation*}
        -\frac{\|\phi\|_{L^{\infty}(C)}(t_{n}-h(\cdot))}{t_{n}-t}\leq{f_{n}(\cdot)-\phi(x_{i}^{\ast})+\varepsilon} \quad\text{on $\partial{U_{i}}$.}
    \end{equation*}
    By the comparison principle for $p$-harmonic functions, we conclude that: 
    \begin{equation*}
        |f_{n}(\cdot)-\phi(x_{i}^{\ast})|\leq{\frac{\|\phi\|_{L^{\infty}(C)}(t_{n}-h(\cdot))}{t_{n}-t}+\varepsilon} \quad\text{on $U_{i}$}.
    \end{equation*}
    Thus, for any $(x,s)\in{[x_{i},x_{i+1}]\times{[t,t_{n}]}}$,
    \begin{equation*}
        |f_{n}(\nu(x,s))-\phi(x_{i}^{\ast})|\lesssim_{p,\Delta}\|\phi\|_{L^{\infty}(C)}\frac{t_{n}-s}{t_{n}-t}+(1+\eta)\|\phi\|_{Lip(C)}(t_{n}-t)^{1/q}.
    \end{equation*}
    Letting $n\rightarrow{\infty}$ yields: 
    \begin{equation*}
        |f(\nu(x,s))-\phi(x_{i}^{\ast})\lesssim_{p,\Delta}\|\phi\|_{L^{\infty}(C)}\frac{1-s}{1-t}+(1+\eta)\|\phi\|_{Lip(C)}(1-t)^{1/2q},
    \end{equation*}
    for all $i$. Optimizing in $t$ for fixed $s\in(0,1)$ gives: 
    \begin{equation*}
        |f(\nu(x,s))-\phi(x)|\lesssim_{p,\Delta}{\big(\|\phi\|_{L^{\infty}(C)}+\|\phi\|_{Lip(C)}(1+\eta)\big)(1-s)^{\frac{1}{2q+1}}}.
    \end{equation*}
    In our argument, $t$ was chosen to be less than $s$. From there, for any $x\in{C}$, $(x,s)$ is either contained in $U_{i}$ for some $i$, or it is contained in $\partial{U_{i}}$ for some $i$. Hence, this last equality holds for all $(x,s)\in{C\times{(0,1)}}$.
\end{proof}

By approximating an arbitrary continuous function from above and below by Lipschitz functions and leveraging the comparison principle for $p$-harmonic functions, we can use Theorem \ref{thm: rate of convergence at the boundary for Lipschitz functions on tilings} to show that: 
\begin{enumerate}
    \item We can extend any continuous function on the boundary of a $p$-harmonic tiling to a $p$-harmonic function on the corresponding graph. Note that the resulting $p$-harmonic function may not have finite $p$-energy. 
    \item We can get quantitative estimates for how close this $p$-harmonic function is to its boundary data, near the boundary of the tiling.
\end{enumerate}
To do this, we will need the following lemma.

\begin{lem}
\label{lem: approximation theorem}
    For any real-valued continuous function $f\in{C(C)}$ with modulus of continuity:
    \begin{equation*}
        \omega(\varepsilon):=\max_{\substack{x,y\in{C} \\ |x-y|\leq{\varepsilon}}}|f(y)-f(x)|,
    \end{equation*}
    there exist sequences of Lipshitz continuous functions $(f_{n}^{+})_{n\geq{1}}$ and $(f_{n}^{-})_{n\geq{1}}$ so that for all $n\in{\mathbb{N}}$, $f_{n}^{-}\leq{f_{n}}\leq{f_{n}^{+}}$, $f_{n}^{+}\rightarrow{f}$ uniformly, $f_{n}^{-}\uparrow{f}$ uniformly, and 
    $\|f_{n}^{+}\|_{Lip}, \|f_{n}^{-}\|_{Lip}\lesssim{n\hspace{1pt}\omega(1/n)}$ for all $n\in{\mathbb{N}}$. 
\end{lem}
\begin{proof}
Define: 
\begin{align*}
    g_{n}^{+}(x):=\max_{|y-x|\leq{\frac{1}{n}}}f(y), && g_{n}^{-}(x):=\min_{|y-x|\leq{\frac{1}{n}}}f(y) 
\end{align*}
By definition, $g_{n}^{-}\leq{f_{n}}\leq{g_{n}^{+}}$. Furthermore, the modulus of continuity of $g_{n}^{+}$ and $g_{n}^{-}$ is bounded above by the modulus of continuity of $f$.
\end{proof}
\begin{thm}
     Suppose $G=(V,E)$ is a connected, planar, uniquely $p$-absorbing graph with vertex degrees at most $\Delta$. Let $C\times{[0,1)}$ be the cylinder tiled by some $p$-harmonic tiling of $G$. Let $\phi:C\rightarrow{\mathbb{R}}$ be a continuous function on $C$. Then for any $p\geq{2}$, there exists a bounded $p$-harmonic function $f:V\rightarrow{\mathbb{R}}$ such that the functions $(f(\nu(x,t)))_{t\geq{0}}$ converge uniformly to $\phi$ as $t\uparrow{1}$: 
    \begin{equation*}
        \lim_{t\uparrow{1}}\|f(\nu(\cdot,t))-\phi\|_{L^{\infty}(C)}=0.
    \end{equation*}
    In fact, if
    \begin{equation*}
        \omega(\delta):=\max_{\substack{x,y\in{C} \\ |x-y|\leq{\delta}}}|\phi(x)-\phi(y)|,
    \end{equation*}
    is the modulus of continuity of $\phi$, then:
    \begin{equation*}
        |f(\nu(x,t))-\phi(x)|\lesssim_{p,\Delta}\omega((1-t)^{\frac{1}{2q+1}}),
    \end{equation*}
    for all $(x,t)\in{C\times{(0,1)}}$.
\end{thm}
The idea behind the proof is to sandwich $f$ between the $p$-harmonic extensions of a pair of Lipschitz functions and then we use the estimates we've developed for Lipschitz functions in Theorem \ref{thm: rate of convergence at the boundary for Lipschitz functions on tilings}.
\begin{figure}[htbp]
\centering
\input{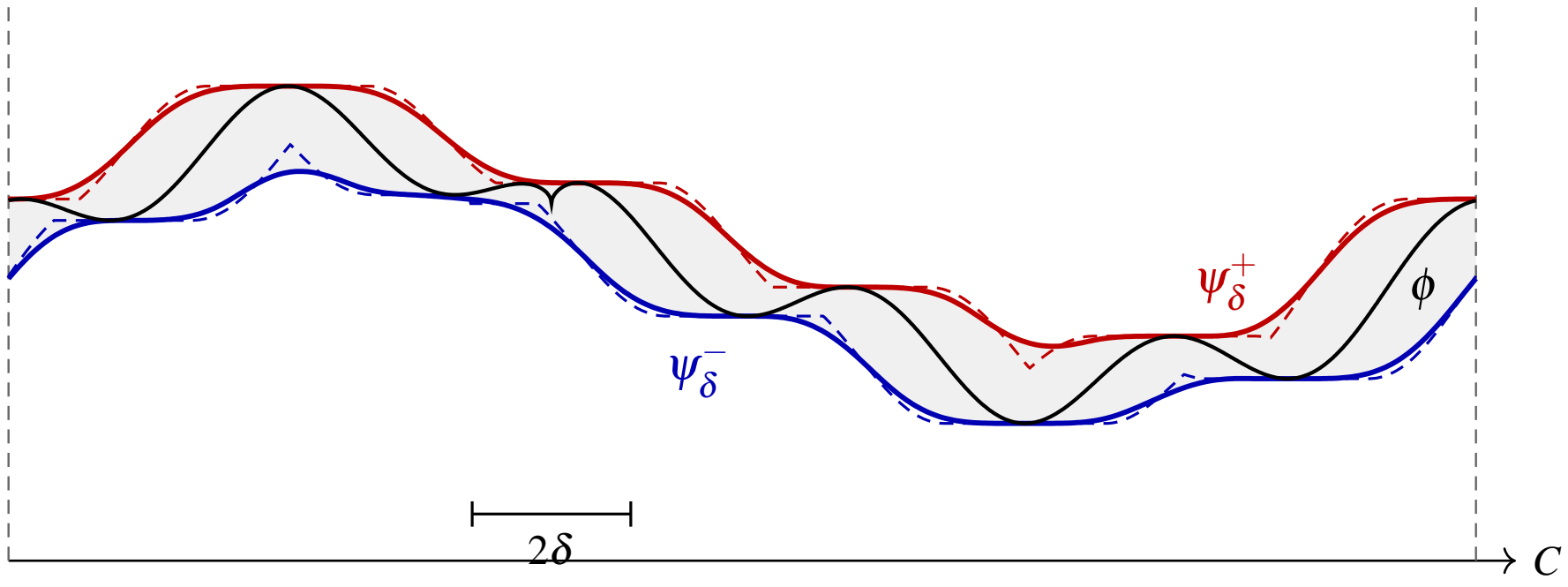}
\caption{The approximation used for continuous boundary data in Section~\ref{sec: uniform convergence for continuous boundary data}: a continuous function $\phi$ on $C$ (black), its upper and lower envelopes $\max_{|y-x|\leq\delta}\phi(y)$ and $\min_{|y-x|\leq\delta}\phi(y)$ (dashed), and their mollifications $\psi_{\delta}^{+}$ and $\psi_{\delta}^{-}$ (solid). These are smooth, satisfy $\psi_{\delta}^{-}\leq\phi\leq\psi_{\delta}^{+}$, and are monotone in $\delta$. By the comparison principle, the $p$-harmonic extensions of $\psi_{\delta_n}^{\pm}$ sandwich the extension of $\phi$.}
\label{fig:sandwich}
\end{figure}

\begin{proof}
    Let $\varphi:\mathbb{R}\rightarrow{\mathbb{R}}$ be a smooth mollifier on $\mathbb{R}$, supported on the interval $[-1,1]$. That is, $\varphi$ is smooth, nonnegative, and $\int_{\mathbb{R}}\varphi(x)dx=1$. Identifying $C=\mathbb{R}/\eta\mathbb{Z}$ with the interval $(-\eta/2,\eta/2]\subseteq{\mathbb{R}}$, for $0<\delta<\eta/2$, let $\varphi_{\delta}:C\rightarrow{\mathbb{R}}$ be the function that agrees with $\delta^{-1}\varphi(\delta^{-1}x)$ on the interval $[-\delta,\delta]\subseteq{C}$, and vanishes elsewhere. Define:
    \begin{align*}
        \phi_{\delta}^{+}(x)&:=\max_{|y-x|\leq{\delta}}f(y), && \psi_{\delta}^{+}(x):=(\varphi_{\delta}\ast\phi_{\delta}^{+})(x), \\
        \phi_{\delta}^{-}(x)&:=\min_{|y-x|\leq{\delta}}f(y), && \psi_{\delta}^{-}(x):=(\varphi_{\delta}\ast\phi_{\delta}^{+})(x).
    \end{align*}
    Then $\psi_{\delta}^{-}, \psi_{\delta}^{+}$ are both smooth and $\psi_{\delta}^{-}(x)\leq{\phi(x)}\leq{\psi_{\delta}^{+}}(x)$ for all $x\in{C}$. Observe that for any $\delta>0$, the modulus of continuity of $\phi_{\delta}^{+}$ and $\phi_{\delta}^{-}$ is bounded above by the modulus of continuity of $\phi$. Hence, 
    \begin{align*}
        \|\psi_{\delta}^{+}\|_{Lip}, \|\psi_{\delta}^{-}\|_{Lip}\lesssim{\delta^{-1}\omega(\delta)}, && \text{and} && \|\psi_{\delta}^{+}-\psi_{\delta}^{-}\|\leq{\omega(2\delta)}\leq{2\omega(\delta)}.     
    \end{align*}
    Additionally, 
    \begin{equation*}
        \psi_{\delta}^{+}(x)=\int_{-\eta/2}^{\eta/2}\delta^{-1}\varphi(\delta^{-1}t)\phi_{\delta}^{+}(x-t)dt=\int_{-1}^{1}\varphi(u)\phi_{\delta}^{+}(x-\delta{u})du,
    \end{equation*}
    where
    \begin{equation}
    \label{eqn: interval we're taking a max over}
        \phi_{\delta}^{+}(x-\delta u)=\max_{y\in{[x-\delta(1+u),x+\delta(1-u)]}}\phi(y).
    \end{equation}
    Because the interval $[x-\delta(1+u),x+\delta(1-u)]$ shrinks as $\delta$ shrinks to $0$, it follows that $\psi_{\delta}^{+}\geq{\psi_{\delta'}^{+}}$ for $\delta'\leq{\delta}$, and, by the exact same argument, $\psi_{\delta}^{-}\leq{\psi_{\delta'}^{-}}$ for $\delta'\leq{\delta}$. Hence, $\psi_{\delta}^{+}\downarrow{\phi}$ and  $\psi_{\delta}^{-}\uparrow{\phi}$ uniformly as $\delta\rightarrow{0^{+}}$. 
    
    Fix $\delta_{n}=2^{-n}$ for all $n\in{\mathbb{N}}$, and let $\psi_{n}^{+}:=\psi_{\delta_{n}}^{+}$, $\psi_{n}^{-}:=\psi_{\delta_{n}}^{-}$. For each $n\in{\mathbb{N}}$, let $f_{n}^{+}:V\rightarrow{\mathbb{R}}$ be a $p$-harmonic function on $G$ such that $\lim\limits_{t\rightarrow{1}^{-}}f_{n}^{+}(\nu(x,t))=\psi_{n}^{+}(x)$, where this convergence is uniform in $x$, produced via the construction employed in the proof of Lemma \ref{lem: existence of nontrivial p-harmonic functions, plus L^1 convergence near the boundary} and Theorem \ref{thm: rate of convergence at the boundary for Lipschitz functions on tilings}. That is, for some sequence $(t_{n,m})_{m\geq{1}}$ such that $t_{n,m}^{+}\rightarrow{1^{-}}$ as $m\rightarrow{\infty}$, if $f_{n,m}^{+}$ is the $p$-harmonic extension of $\psi_{n}^{+}|_{V\setminus{V_{t_{n,m}^{+}}}}$ to all of $V$, then the limit, 
    \begin{equation*}
        f_{n}^{+}(v):=\lim\limits_{m\rightarrow{\infty}}f_{n,m}^{+}(v),    
    \end{equation*}
    exists for all $v\in{V}$, and the resulting function $f_{n}^{+}$ is $p$-harmonic on $G$ with the property that $\lim\limits_{t\rightarrow{1}^{-}}f_{n}^{+}(\nu(x,t))=\psi_{n}^{+}(x)$. Similarly, for some sequence $(t_{n,m}^{-})_{m\geq{1}}$, such that $t_{n,m}^{-}\rightarrow{1^{-}}$, if $f_{n,m}^{-}$ is the $p$-harmonic extension of $\psi_{n}^{-}|_{V\setminus{V_{t_{n,m}^{-}}}}$ to all of $V$, the limit:  
    \begin{equation*}
        f_{n}^{-}(v):=\lim\limits_{m\rightarrow{\infty}}f_{n,m}^{-}(v),    
    \end{equation*}
    exists for all $v\in{V}$ and the resulting function $f_{n}^{-}$ is $p$-harmonic on $G$ with the property that $\lim\limits_{t\rightarrow{1}^{-}}f_{n}^{-}(\nu(x,t))=\psi_{n}^{-}(x)$.

    A priori, we have a different sequences $(t_{n,m}^{+})_{m\geq{1}}$ and $(t_{n,m}^{-})_{m\geq{1}}$ for every $n$, however, via a diagonalization argument, it is actually possible to choose a single sequence $t_{m}\uparrow{1}$ so that if $f_{n,m}^{+}$ and $f_{n,m}^{-}$ are the $p$-harmonic extensions of $\psi_{n}^{+}|_{V\setminus{V_{t_{m}}}}$ and $\psi_{n}^{-}|_{V\setminus{V_{t_{m}}}}$  to all of $V$, then the limits:
    \begin{align*}
        f_{n}^{+}(v):=\lim\limits_{m\rightarrow{\infty}}f_{n,m}^{+}(v), && f_{n}^{-}(v):=\lim\limits_{m\rightarrow{\infty}}f_{n,m}^{-}(v). 
    \end{align*}
    both exist for all $n$ and $v$, and the resulting functions $f_{n}^{+}$ and $f_{n}^{-}$ are both $p$-harmonic on $G$ and satisfy $\lim\limits_{t\rightarrow{1}^{-}}f_{n}^{+}(\nu(x,t))=\psi_{n}^{+}(x)$, $\lim\limits_{t\rightarrow{1}^{-}}f_{n}^{-}(\nu(x,t))=\psi_{n}^{-}(x)$. Hence, by the comparison principle, if $n_{1}\leq{n_{2}}$, then $f^{+}_{n_{1},m}\geq{f^{+}_{n_{2},m}}$ and $f^{-}_{n_{1},m}\leq{f^{-}_{n_{2},m}}$ for all $m$. Taking a limit as $m\rightarrow{\infty}$, it follows that $f_{n_{1}}^{+}\geq{f^{-}_{n_{2}}}$ and $f^{-}_{n_{1}}\leq{f^{-}_{n_{2}}}$ for $n_{1}\leq{n_{2}}$. Because the sequences of functions $(f_{n}^{+})_{n\geq{1}}$ and $(f_{n}^{-})_{n\geq{1}}$ are both monotone and bounded in absolute value by $\|\phi\|_{L^{\infty}(C)}$, the limits: 
    \begin{align*}
        f^{+}(v):=\lim_{n\rightarrow{\infty}}f_{n}^{+}(v), && f^{-}(v):=\lim_{n\rightarrow{\infty}}f_{n}^{+}(v),
    \end{align*}
    both exist for all $v\in{V}$, and the resulting functions $f^{+}$ and $f^{-}$ are both $p$-harmonic on $G$. In fact, these functions agree.
    
    To see why, recall that $\|\psi^{+}_{n}-\psi^{-}_{n}\|_{\infty}\leq{2\omega(\delta_{n})}$. Hence, by the comparison principle, we have that $|f^{+}_{n,m}-f^{-}_{n,m}|\leq{\omega(\delta_{n})}$ for all $m$ and $n$. Taking the limit as $m\rightarrow{\infty}$ and then another limit as $n\rightarrow{\infty}$, we get that $f:=f^{+}=f^{-}$. The function $f:V\rightarrow{\mathbb{R}}$ is $p$-harmonic. It suffices to verify that the functions $f(\nu(x,t))_{t\geq{0}}$ converge uniformly to $\phi$ as $t\uparrow{1}$, with the prescribed rate. 

    By the triangle inequality, along with Theorem \ref{thm: rate of convergence at the boundary for Lipschitz functions on tilings}, we have that: 
    \begin{align*}
        |f(\nu(x,t))-\phi(x)|&\leq{|f(\nu(x,t))-f_{n}^{+}(\nu(x,t))|+|f_{n}^{+}(\nu(x,t))-\psi_{n}^{+}(x)|+|\psi_{n}^{+}(x)-\phi(x)|} \\ 
        &\lesssim_{p,\Delta}{2\omega(\delta_{n})+(1+\eta)\delta^{-1}\omega(\delta_{n})(1-t)^{\frac{1}{2q+1}}+\omega(\delta_{n})},
    \end{align*}    
    for any $(x,t)\in{C\times{(0,1)}}$ and $n\in{\mathbb{N}}$. Select $n$ so that $1-\delta_{n-1}^{2q+1}\leq{t}\leq{1-\delta_{n}^{2q+1}}$. then: 
    \begin{align*}
         |f(\nu(x,t))-\phi(x)|\lesssim_{p,\Delta}\omega(\delta_{n}). 
    \end{align*}
    Equivalently, 
    \begin{equation*}
        |f(\nu(x,t))-\phi(x)|\lesssim_{p,\Delta}\omega((1-t)^{\frac{1}{2q+1}}),
    \end{equation*}
    for all $(x,t)\in{C\times{(0,1)}}$.
\end{proof}

\end{document}